\documentclass{article}

\usepackage[a4paper]{geometry}
\usepackage{enumerate}
\usepackage{amsmath}
\usepackage{amssymb,latexsym}
\usepackage{amsthm}
\usepackage{xcolor}
\usepackage{cancel}
\usepackage{graphicx}
\usepackage{cite}
\usepackage{longtable}
\usepackage{amscd}
\usepackage{lineno}
\usepackage{ifthen}
\usepackage{verbatim}
\usepackage{comment}

\makeatletter
\usepackage[mathscr]{eucal}
\usepackage{hyperref}
\usepackage{comment}
\let\wfs@comment@comment\comment
\let\comment\@undefined

\usepackage{changes}
\let\wfs@changes@comment\comment
\let\comment\@undefined

\newcommand\comment{%
    \ifthenelse{\equal{\@currenvir}{comment}}
    {\wfs@comment@comment}
    {\wfs@changes@comment}%
}
\makeatother

\definechangesauthor[name=Daniele, color=red]{DAN}
\definechangesauthor[name=Giuseppe, color=green]{GIUS}

\def\cS{\mathcal S}

\def\Tr{{\rm Tr}}

\DeclareMathOperator{\Gal}{Gal}

\DeclareMathOperator{\Norm}{N}

\newtheorem{theorem}{Theorem}[section]
\newtheorem{lemma}[theorem]{Lemma}
\newtheorem{proposition}[theorem]{Proposition}
\newtheorem{corollary}[theorem]{Corollary}

\newtheorem{definition}[theorem]{Definition}
\newtheorem{remark}[theorem]{Remark}

\title{The classification of exceptional scattered polynomials}

\author{Daniele Bartoli\thanks{Dipartimento di Matematica e Informatica, Universit\`a degli studi di Perugia, Perugia, Italy. daniele.bartoli@unipg.it}\and
Alessandro Giannoni\thanks{Dipartimento di Matematica e Applicazioni ``R. Caccioppoli", Universit\`a di Napoli Federico {II}, Napoli, Italy. alessandro.giannoni@unina.it}\and
Giovanni Zini\thanks{Dipartimento di Scienze Fisiche, Informatiche e Matematiche, Universit\`a degli Studi di Modena e Reggio Emilia, Modena, Italy. giovanni.zini@unimore.it}}

\date{}

\begin{document}

\maketitle

\begin{abstract}
We classify exceptional scattered \(q\)-linearized polynomials $f(x)$ of prescribed index $\ell$ over finite fields. The approach is based on the monodromy groups of the rational function \(f(X)/X^{q^\ell}\), the associated fibre-product curve encoding the scatteredness condition, and Hering's classification of
transitive finite linear groups. We isolate the role of the linear
components of this curve, formulate the correspondence between suborbits of
one-point stabilizers and irreducible components of the scatteredness curve,
and exclude the Hering alternatives by combining group-theoretic subdegree
information, Hasse--Weil estimates, local degree estimates at infinity, 
and computer-aided computation for the sporadic cases.
The one-dimensional semilinear alternative provides the so-called pseudoregulus monomials, while 
the two-dimensional special linear alternative is shown to force the so-called Lunardon-Polverino binomial shape. 
Such monomials and binomials turn out to be the only exceptional scattered polynomials.
\end{abstract}


\section{Introduction}

For \(q\) a prime power and \(n\) a positive integer, let
\(\mathbb{F}_{q^n}\) be a finite field with \(q^n\) elements. A
\(q\)-linearized polynomial
\[
f(x)=\sum_{i=0}^{n-1} a_i x^{q^i} \in \mathbb{F}_{q^n}[x]
\]
is said to be \emph{scattered} of index
\(\ell \in \{0,\ldots,n-1\}\) over \(\mathbb{F}_{q^n}\) if, for any
\(y,z \in \mathbb{F}_{q^n}^*\),
\[
\frac{f(y)}{y^{q^\ell}}=\frac{f(z)}{z^{q^\ell}}
\Longrightarrow
\frac{y}{z}\in \mathbb{F}_{q};
\]
see \cite{MR3812212,MR3543528}. The \(q\)-degree of a linearized polynomial
\(f(x)=\sum_{i=0}^{n-1} a_i x^{q^i}\) is defined as
\[
\deg_q(f)=\max\{i : a_i \neq 0\}.
\]
For a scattered polynomial \(f(x)\) of index \(\ell\) and \(q\)-degree \(k\),
we denote by $d$ the integer
\[
d:=\max\{k,\ell\}.
\]

Scattered polynomials \(f(x) \in \mathbb{F}_{q^n}[x]\) are connected with
\emph{scattered \(\mathbb{F}_q\)-subspaces} with respect to a Desarguesian
spread. Viewing \(\mathbb F_{q^n}^r\) as an \(rn\)-dimensional vector
space over \(\mathbb F_q\), we define the Desarguesian \(n\)-spread $\mathcal{S}$ as the collection of the
\(\mathbb F_q\)-subspaces
\[
\{\lambda v:\lambda\in\mathbb F_{q^n}\},
\qquad
v\in \mathbb F_{q^n}^r\setminus\{0\},
\]
each of dimension \(n\) over \(\mathbb F_q\). An \(\mathbb{F}_{q}\)-subspace
\(U\) of \(\mathbb F_{q^n}^r\) is \emph{scattered} with respect to $\mathcal{S}$ if \(U\)
meets every element of $\mathcal{S}$ in an \(\mathbb{F}_{q}\)-space of dimension at
most \(1\); see \cite{MR3329986}. The polynomial
\(f(x) \in \mathbb{F}_{q^n}[x]\) is scattered of index \(\ell\) if and only if the set
\[
U_f=\{(x^{q^\ell},f(x)) \colon x \in \mathbb{F}_{q^n}\}
\]
is a scattered \(\mathbb{F}_q\)-subspace of
\(\mathbb{F}_{q^n} \times \mathbb{F}_{q^n}\) with respect to the Desarguesian spread $\cS$; see \cite{MR3812212,MR3543528}.

Scattered \(\mathbb{F}_q\)-subspaces have applications in different areas
of mathematics, such as translation hyperovals \cite{MR1289081},
translation caps in affine spaces \cite{MR3800841}, two-intersection sets
\cite{MR1772206}, blocking sets \cite{MR1790075}, translation spreads of
the Cayley generalized hexagon \cite{MR3403178}, finite semifields
\cite{zbMATH06536325}, and graph theory \cite{MR818812}. Of particular
interest is the connection between scattered subspaces and linear codes,
namely MRD codes \cite{MR4143090,zini2021scattered,MR3543528}, whose
relevance in communication theory relies on their applications to random
linear network coding \cite{MR2450762} and cryptography
\cite{gabidulin1991ideals}.

A scattered polynomial of index \(\ell\) over \(\mathbb{F}_{q^n}\) is said
to be \emph{exceptional} if it is scattered, with respect to the same index
\(\ell\), over infinitely many extensions
\(\mathbb{F}_{q^{nm}}\) of \(\mathbb{F}_{q^n}\).
While several families of scattered polynomials have been constructed in
recent years, only two families of exceptional polynomials are known so far:
\begin{itemize}
    \item monomials of pseudoregulus type: \(f(x)=x^{q^s}\) of index \(0\) or $f(x)=x$ of index $s$, with \(\gcd(s,n)=1\);
    see \cite{MR3199027};
    \item binomials of Lunardon--Polverino type, or LP type: \(
    f(x)=\delta x+x^{q^{2s}}\) of index \(s\), with \(\gcd(s,n)=1\) and \(\Norm_{q^n/q}(\delta)\neq 1\); see \cite{MR1749427}.
\end{itemize}
The natural problem of classifying exceptional scattered polynomials has
been solved for indices \(0\) and \(1\), and for index \(2\) when $q$ is odd; see
\cite{MR4190573,MR3812212}. It has also been solved for prime values of
\(d\) by Ferraguti and Micheli \cite{MR4163074}. Further progress, including the case when $d$ is odd and partial reductions when $d$ is even, was obtained by
Bartoli, Giulietti and Zini \cite{bartoli2022towards}.

In the investigation of exceptional scattered polynomials of index \(\ell\),
we can assume that a \(q\)-linearized polynomial
\(f(x) \in \mathbb{F}_{q^n}[x]\) is \(\ell\)-normalized, in the following
sense described in \cite{MR3812212,MR4190573}:
\begin{itemize}
    \item[(i)] the \(q\)-degree \(k\) of \(f(x)\) is smaller than \(n\);
    \item[(ii)] \(f(x)\) is monic;
    \item[(iii)] the coefficient of \(x^{q^\ell}\) in \(f(x)\) is zero;
    \item[(iv)] if \(\ell>0\), then the coefficient of \(x\) in \(f(x)\) is nonzero.
\end{itemize}

In this setting, the main result of this paper is the classification of exceptional scattered
\(\ell\)-normalized \(q\)-linearized polynomials for any $q$ and $\ell$, stated in the following theorem.

\begin{theorem}[Main classification]\label{th:main-reduction}
Let \(f(x) \in \mathbb{F}_{q^n}[x]\) be an exceptional scattered
\(\ell\)-normalized \(q\)-linearized polynomial of index \(\ell\) and \(q\)-degree \(k\), and let $d:=\max\{k,\ell\}$. Then \(f(x)\) is one of the two known families: either a
monomial of pseudoregulus type or a binomial of LP type.
\end{theorem}

The paper is organized as follows. Section \ref{sec:hering} recalls Hering's results on finite transitive linear groups, applied in the context of monodromy groups of polynomials $f(x)-tx^{q^\ell}$. Section \ref{sec:scatt} introduces the plane curve $\mathcal{C}_f$ whose rational points describe the scatteredness condition of $f$. Section \ref{sec:mon} connects the action of the monodromy groups with the components of the curve $\mathcal{C}_f$. Section \ref{sec:shift} provides a tool to restrict the range of the index in the search for exceptional polynomials. Then the whole machinery is applied to deal with the possibilities for the monodromy groups: the infinite families other than the two-dimensional special linear one are dealt with in Section \ref{sec:non-hering}, the two-dimensional special linear case is considered in Section \ref{sec:SL2}, and the sporadic cases are studied in Section \ref{sec:sporadic}. Altogether, the results yield the proof of the main classification, Theorem \ref{th:main-reduction}.

\section{Results from Hering's classification}\label{sec:hering}

We by introducing some group-theoretic notation that will be used throughout the paper.

We denote by $p$ a prime number, and by $\mathbb{F}_q$ a finite field of order $q$, for any power $q$ of $p$. The general linear, the special linear, and the general semilinear groups of rank $d$ over $\mathbb{F}_q$ will be denoted as usual by ${\rm GL}(d,q)$, ${\rm SL}(d,q)$, and $\Gamma L(d,q)={\rm GL}(d,q)\rtimes {\rm Aut}(\mathbb{F}_q)$, respectively.

\begin{definition}\label{def:GammaLq}
Let \(Q=q^s\).
Consider the group
\[
\Gamma L_q(e,Q)={\rm GL}(e,Q)\rtimes \Gal(\mathbb F_Q/\mathbb F_q)
\]
of the semilinear transformations of the \(e\)-dimensional \(\mathbb F_Q\)-space \(\mathbb F_Q^e\) whose field
automorphism part belongs to
$\Gal(\mathbb F_Q/\mathbb F_q)$. 
Given an $\mathbb{F}_q$-basis $\mathcal{B}$ of $\mathbb{F}_Q$, we consider the natural isomorphism $\varphi_{\mathcal{B}}:\mathbb{F}_Q^e\to\mathbb{F}_q^{es}$ defined by $\mathcal{B}$ and the associated Desarguesian $s$-spread $\mathcal{D}_{\mathcal{B}}$ of $\mathbb{F}_q^{es}$; then $\varphi_{\mathcal{B}}\circ \Gamma L_q(e,Q)\circ\varphi_{\mathcal{B}}^{-1}$ is a subgroup of ${\rm GL}(es,q)$, and acts on $\mathcal{D}_{\mathcal{B}}$.
When the choice of $\mathcal{B}$ is not relevant, we will denote $\varphi_{\mathcal{B}}\circ \Gamma L_q(e,Q)\circ\varphi_{\mathcal{B}}^{-1}$ simply by $\Gamma L_q(e,Q)$, so that $\Gamma L_q(e,Q)$ is a subgroup of ${\rm GL}(es,q)$ in its natural action on $\mathbb{F}_q^{es}$. Note that changing the basis $\mathcal{B}$ corresponds to conjugating $\Gamma L_q(e,Q)$ by an element of ${\rm GL}(es,q)$ mapping $\mathcal{D}_{\mathcal{B}}$ to the Desarguesian spread associated with the new basis.
\end{definition}

As usual, ${\rm Sp}(e,Q)$ denotes the symplectic group when $e$ is even, i.e. the subgroup of ${\rm GL}(e,Q)$ consisting of the isometries of a non-degenerate alternating bilinear form on $\mathbb{F}_Q^{e}$. When $Q$ is even, we will also consider the Cartan--Dickson--Chevalley exceptional group $G_2(Q)$ in its classical six-dimensional representation as a subgroup of ${\rm Sp}(6,Q)$; see \cite[Sections 4.3 and 4.4]{WilsonFSG}. 
More generally, when $L$ is a field and $V$ is an $L$-vector space, ${\rm GL}(V,L)$ is the general $L$-linear group over $V$; analogous notation holds for the other classical groups that we have mentioned above.

We shall use the classification of finite transitive linear groups, which was performed by Hering in \cite{Hering1974,Hering1985} building on \cite{Hering1968}; see \cite[Lemma 3.1]{LPS} and \cite{bartoli2022towards}.
If $G\leq {\rm GL}(d,q)$ is transitive in its natural action on the $1$-dimensional $\mathbb{F}_q$-subspaces of $V=\mathbb{F}_q^d$, Hering proved that either some sporadic cases for $q$ and $d$ occur, or there exists a field $L$ such that $V$ is an $L$-vector space, $G$ is semilinear on the $L$-space $V$, and $G$ contains a normal subgroup isomorphic to ${\rm SL}(V,L)$, or ${\rm Sp}(V,L)'$, or $G_2(L)^\prime$. In particular, $L$ is defined as a subset of ${\rm Hom}_{\mathbb{F}_p}(V,V)$ with the property of being maximal with respect to the two conditions of being a field (as a subring of ${\rm Hom}_{\mathbb{F}_p}(V,V)$) and being normalized by $G$. Since $|V|=q^d$ and $L$ contains the field $\mathcal{F}_q=\{v\mapsto\lambda v\colon \lambda\in\mathbb{F}_q\}$ of order $q$, we have that $L$ is isomorphic to $\mathbb{F}_{q^{d/e}}$ for some divisor $e$ of $d$. Moreover, $G$ commutes with $\mathcal{F}_q$ elementwise. Therefore, $G$ is a subgroup of $\Gamma L_q(e,q^{d/e})$ as defined above, and $G$ acts on $V\cong \mathbb{F}_{q^{d/e}}^e$ as a subgroup of $\Gamma L_q(e,q^{d/e})$ in its natural action. The result by Hering can now be summarized as follows.

\begin{theorem}\cite[Lemma 3.1]{LPS}
Let $G\leq {\rm GL}(d,q)$ be transitive in its natural action on the $1$-dimensional $\mathbb{F}_q$-subspaces of $\mathbb{F}_q^d$. Then one of the following cases holds:
\begin{enumerate}
    \item
    \[
    {\rm SL}(e,q^{d/e}) \trianglelefteq G
    \leq \Gamma L_q(e,q^{d/e}),
    \quad\mbox{for some divisor }e \mbox{ of }d;\]

    \item
    \[
    {\rm Sp}(e,q^{d/e})' \trianglelefteq G\leq \Gamma L_q(e,q^{d/e}),
\quad\mbox{for some even divisor }e\geq4 \mbox{ of }d;\]
    \item
    \[
    G_2(q^{d/6})^\prime \trianglelefteq G
    \leq \Gamma L_q(6,q^{d/6}),
    \quad \mbox{ where }q\mbox{ is even and }6\mid d;
    \]
    \item
    \[
    (q,d)\in\{(5,2),(7,2),(11,2),(19,2),(23,2),(29,2),(59,2),(2,4),(3,4),(3,6)\}.
    \]
\end{enumerate}
\end{theorem}

We apply Hering's result
to the geometric and arithmetic monodromy groups associated with the cover
defined by the rational function \(f(X)/X^{q^\ell}\), where $f(x)\in\mathbb{F}_{q^n}[x]$ is an $\ell$-normalized $\mathbb{F}_q$-linearized polynomial of $q$-degree $k$, and $d=\max\{\ell,k\}$; see
\cite[Theorem~3]{bartoli2022towards}.
In fact,
put
\[
\phi(X)=\frac{f(X)}{X^{q^\ell}}\in \mathbb{F}_{q^n}(X),\quad t=\phi(X).
\]
Let \(F\) be the Galois closure of the separable extension
\(\mathbb{F}_{q^n}(X)/\mathbb{F}_{q^n}(t)\). We denote by
\[G_{\rm arith}:=\operatorname{Gal}(F/\mathbb{F}_{q^n}(t))\]
the arithmetic monodromy group of $\mathbb{F}_{q^n}(X)/\mathbb{F}_{q^n}(t)$ (or of $\phi(X)$), and by
\[G_{\rm geom}:=\operatorname{Gal}(F\overline{\mathbb{F}}_{q^n}/\overline{\mathbb{F}}_{q^n}(t))\]
the geometric monodromy group (of $\mathbb{F}_{q^n}(X)/\mathbb{F}_{q^n}(\phi(X))$, or of $\phi(X)$), which is a normal subgroup of $G_{\rm arith}$.
Notice that $\frac{f(x)}{x}-tx^{q^\ell-1}\in \overline{\mathbb{F}}_{q^n}(t)[x]$ is irreducible over $\overline{\mathbb{F}}_{q^n}(t)$, so that $G_{\rm arith}$ and $G_{\rm geom}$ act faithfully and transitively on the $q^d-1$ roots of $\frac{f(x)}{x}-tx^{q^\ell-1}$. Moreover, the roots of the $\mathbb{F}_q$-linearized polynomial $x\left(\frac{f(x)}{x}-tx^{q^\ell-1}\right)=f(x)-tx^{q^\ell}$ form a $d$-dimensional $\mathbb{F}_q$-vector space $V$. Therefore, $G_{\rm arith}$ and $G_{\rm geom}$ act on $V$ as subgroups of ${\rm GL}(V,\mathbb{F}_q)={\rm GL}(d,q)$ in its natural action on $V$; such actions of $G_{\rm arith}$ and $G_{\rm geom}$ are transitive on the $1$-dimensional $\mathbb{F}_q$-subspaces of $V$.
We can then apply Hering's result as follows; see also \cite[Theorem 5]{bartoli2022towards}.

\begin{theorem}\label{th:hering_here}
Let \(f(x) \in \mathbb{F}_{q^n}[x]\) be an \(\ell\)-normalized
$\mathbb{F}_q$-linearized polynomial of \(q\)-degree \(k<n\), and let
\(d := \max\{k,\ell\}\).
Then one of the
following cases holds:
\begin{enumerate}
    \item
    \[
    {\rm SL}(e,q^{d/e}) \trianglelefteq G_{\rm geom}\trianglelefteq G_{\rm arith}\leq \Gamma L_q(e,q^{d/e}),
    \quad\mbox{for some divisor }e \mbox{ of }d;\]

    \item
    \[
    {\rm Sp}(e,q^{d/e})' \trianglelefteq G_{\rm geom}\trianglelefteq G_{\rm arith}\leq \Gamma L_q(e,q^{d/e}),
\quad\mbox{for some even divisor }e\geq4 \mbox{ of }d;\]
    \item
    \[
    G_2(q^{d/6})^\prime \trianglelefteq G_{\rm geom}\trianglelefteq G_{\rm arith}\leq \Gamma L_q(6,q^{d/6}),
    \quad \mbox{ where }q\mbox{ is even and }6\mid d;
    \]
    \item
    \[
        (q,d)\in\{(5,2),(7,2),(11,2),(19,2),(23,2),(29,2),(59,2),(2,4),(3,4),(3,6)\}.
    \]
\end{enumerate}
\end{theorem}

\begin{remark}\label{rem:spprime}
In case {\rm (2)} of Theorem \ref{th:hering_here} one has ${\rm Sp}(e,Q)'={\rm Sp}(e,Q)$, with $Q=q^{d/e}$, unless $(e,Q)=(4,2)$. Since $Q=q^{d/e}$, the equality $(e,Q)=(4,2)$ forces $(q,d)=(2,4)$, which is one of the sporadic pairs in case {\rm (4)} and is dealt with in Section \ref{sec:sporadic}. Hence, in Proposition \ref{prop:symplectic} we may and do assume ${\rm Sp}(e,Q)\trianglelefteq G_{\rm geom}$.
\end{remark}

\section{The scatteredness curve and its linear components}\label{sec:scatt}

Let
\(
f(x)=\displaystyle{\sum_{j\in J}a_jx^{q^j}}\in\mathbb{F}_{q^n}[x]
\)
be an $\ell$-normalized \(\mathbb{F}_q\)-linearized polynomial, where $J\subseteq\{0,\ldots,n-1\}$ and $a_j\ne0$ for all $j\in J$.
Notice that $\ell\notin J$ as $f(x)$ is $\ell$-normalized.
Consider the polynomial
\[N_f(X,Y):=X^{q^\ell}f(Y)-Y^{q^\ell}f(X)\in\mathbb{F}_{q^n}[X,Y].
\]
We have $N_f(0,Y)=0$, $N_f(X,0)=0$, and $N_f(\lambda Y,Y)=0$ for all $\lambda\in\mathbb{F}_q^*$. Thus $XY^q-X^qY$ divides $N_f(X,Y)$, and we can define the projective curve $\mathcal{C}_f$ by the following affine equation:

\begin{equation}\label{eq:curve}
\mathcal C_f:\quad
\frac{X^{q^\ell}f(Y)-Y^{q^\ell}f(X)}{XY^q-X^qY}=0.
\end{equation}
We call $\mathcal{C}_f$ the scatteredness curve, because of the following straightforward remark.

\begin{remark}\label{rem:scat}
The polynomial $f(x)\in\mathbb{F}_{q^n}[x]$ is scattered of index $\ell$ if and only if $\mathcal{C}_f$ has no $\mathbb{F}_{q^n}$-rational affine point $(x_0,y_0)$ with $x_0y_0\left(x_0y_0^q-x_0^qy_0\right)\ne0$.
\end{remark}

We define
\begin{equation}\label{eq:h}
h(f,\ell):=\gcd\{|\ell-j|:j\in J\}.
\end{equation}
The quantity $h(f,\ell)$ plays a role in controlling the linear components of $\mathcal{C}_f$.
In particular, Lemma \ref{lem:linear-components} shows that the condition \(h(f,\ell)=1\) corresponds to the absence of residual linear components of $\mathcal{C}_f$ after the trivial \(\mathbb F_q\)-linear components have been removed.

\begin{lemma}\label{lem:linear-components}
The lines $Y=0$ and $X-\lambda Y=0$ with $\lambda\in\mathbb{F}_q$ are not components of $\mathcal{C}_f$.
For \(\lambda\in\overline{\mathbb F}_q^\ast\), the line \(X-\lambda Y=0\) is a component of \(N_f(X,Y)=0\) if and only if 
\(\displaystyle{\lambda\in \mathbb F_{q^{h(f,\ell)}}^{\ast}}\).
In particular, $h(f,\ell)=1$ if and only if \(\mathcal C_f\) has no linear components of the form \(X-\lambda Y=0\) with
\(\lambda\in\overline{\mathbb F}_q\).
Moreover, $\mathcal{C}_f$ has no linear components other than the lines $X-\lambda Y=0$ with $\lambda\in\mathbb{F}_{q^{h(f,\ell)}}\setminus\mathbb{F}_q$.
\end{lemma}

\begin{proof}
Substituting \(X=\lambda Y\) in \(N_f(X,Y)\), we obtain
\[
N_f(\lambda Y,Y)
=
(\lambda Y)^{q^\ell}f(Y)-Y^{q^\ell}f(\lambda Y)=\sum_{j\in J}a_j\left(\lambda^{q^\ell}-\lambda^{q^j}\right)Y^{q^\ell+q^j}.
\]
Thus \(X-\lambda Y\) divides \(N_f(X,Y)\) if and only if
\(\lambda^{q^\ell}=\lambda^{q^j}\) for every \(j\in J\).
Since the Frobenius powers $q^j$ and $q^\ell$ are automorphisms of $\overline{\mathbb{F}}_q$, we can apply the inverse of the power $q^{\min\{j,\ell\}}$ to deduce that $\lambda^{q^\ell}=\lambda^{q^j}$ if and only if $\lambda^{q^{|\ell-j|}}=\lambda$.
Hence, \(X-\lambda Y\) divides \(N_f(X,Y)\) if and only if
\[
\lambda\in \bigcap_{j\in J}\mathbb F_{q^{|\ell-j|}}
=
\mathbb{F}_{q^{h(f,\ell)}}\,.
\]
Since $f(x)$ is $\ell$-normalized, the lines $Y=0$ and $X-\lambda Y=0$ with $\lambda\in\mathbb{F}_q$ are simple components of $N_f(X,Y)=0$.
The denominator in $N_f(X,Y)/(XY^q-X^qY)$ removes exactly such $q+1$ lines. Therefore, the line $X-\lambda Y=0$ is a component of $\mathcal{C}_f$ if and only if $\lambda\in\mathbb{F}_{q^{h(f,\ell)}}\setminus\mathbb{F}_q$.
In particular, such components of $\mathcal{C}_f$ do not exist if and only if $h(f,\ell)=1$. 

Finally, suppose by contradiction that $\mathcal{C}_f$ has a linear component different from the lines $X-\lambda Y=0$ with $\lambda\in\mathbb{F}_{q^{h(f,\ell)}}$.
Such a component is either a line $Y=\mu$ with $\mu\in\overline{\mathbb{F}}_q$, or a line $X-\lambda Y=\mu$ with $\lambda,\mu\in\overline{\mathbb{F}}_q$ and $\mu\ne0$.
The first possibility does not occur: the line $Y=0$ is not a component of $\mathcal{C}_f$, while for $\mu\ne0$ the polynomial
\[
N_f(X,\mu)=X^{q^\ell}f(\mu)-\mu^{q^\ell}f(X)
\]
contains the nonzero monomial $-\mu^{q^\ell}a_kX^{q^k}$, where $k=\deg_q(f)\neq\ell$, and hence is not identically zero.
Then $\mathcal{C}_f$ has a linear component $X-\lambda Y=\mu$ with $\lambda,\mu\in\overline{\mathbb{F}}_q$ and $\mu\ne0$, and the following polynomial is identically zero:
\[
N_f(\lambda Y+\mu,Y)=\sum_{j\in J}a_j\left(\lambda^{q^\ell}-\lambda^{q^j}\right)Y^{q^\ell+q^j}+\mu^{q^\ell}f(Y)-Y^{q^\ell}f(\mu)=0.
\]
Since $f$ is $\ell$-normalized, this yields a contradiction: if $\ell=0$, then the monomial of $q$-degree $k=\deg_q(f)$ is $\mu a_kY^{q^k}$; if $\ell>0$, then the monomial of $q$-degree zero is $\mu^{q^\ell}a_0Y$.
\end{proof}

When investigating the irreducible components of $\mathcal{C}_f$ over the field of definition $\mathbb{F}_{q^n}$ or an algebraic extension field, we will call absolutely irreducible those components which are irreducible over the algebraic closure $\overline{\mathbb{F}}_{q^n}$.

\section{Monodromy groups and irreducible components}\label{sec:mon}

With the same notation as above, we consider an $\ell$-normalized $q$-linearized polynomial $f(x)\in \mathbb{F}_{q^n}[x]$ with $q$-degree $k$ and $d=\max\{k,\ell\}$, the rational function \(\displaystyle{
\phi(X):=\frac{f(X)}{X^{q^\ell}}}\in \mathbb{F}_{q^n}(X)\), the transcendental $t=\phi(X)$ over $\mathbb{F}_{q^n}$, and the arithmetic and geometric Galois groups of $\mathbb{F}_{q^n}(X)/\mathbb{F}_{q^n}(t)$, denoted respectively by $G_{\rm arith}$ and $G_{\rm geom}$. Recall that $G_{\rm arith}$ and $G_{\rm geom}$ act as transitive permutation groups on the $q^d-1$ roots of $\displaystyle{\frac{f(x)}{x}-t x^{q^\ell-1}\in\overline{\mathbb{F}}_{q^n}(t)[x]}$, or, equivalently, on the $q^d-1$ points of a geometric generic fiber of the cover $\phi:\mathbb{P}^1\to\mathbb{P}^1$, $X\mapsto t=\phi(X)$.

If $P$ is a point of a geometric generic fibre of
$\phi$, \((G_{\rm geom})_P\) and \((G_{\rm arith})_P\) denote as usual the stabilizers of $P$ in $G_{\rm geom}$ and $G_{\rm arith}$; their orbits on the geometric fibre are called geometric and arithmetic suborbits, respectively.

\begin{lemma}\label{lem:suborbits-components}
Let \(P\) be a point of a geometric generic fibre of
$\phi$, and consider the scatteredness curve $\mathcal{C}_f$ defined in Equation \eqref{eq:curve}.
Then the absolutely irreducible components of \(\mathcal C_f\), together with the lines $X-\lambda Y$ for $\lambda\in\mathbb{F}_q^*$, correspond bijectively to the orbits of \((G_{\rm geom})_P\) on the geometric fibre.
The components of $\mathcal{C}_f$ which are defined over \(\mathbb F_{q^n}\) and irreducible over $\mathbb{F}_{q^n}$, together with the lines $X-\lambda Y$ for $\lambda\in\mathbb{F}_q^*$, correspond to the orbits of \((G_{\rm arith})_P\) on the geometric fibre.

Moreover, if \(\Omega\) is a geometric (resp. arithmetic) suborbit, then the corresponding absolutely irreducible component (resp. component irreducible over $\mathbb{F}_{q^n}$) has degree with respect to $X$ equal to \(|\Omega|\); the same holds for the degree with respect to $Y$.
In particular, the lines $X-\lambda Y$ with $\lambda\in\mathbb{F}_q^\ast$ correspond to the $q-1$ singleton orbits given by the nonzero $\mathbb{F}_q$-scalar multiples of $P$.
Also, if an arithmetic suborbit has length at most
\(s\), then the corresponding component defined over \(\mathbb{F}_{q^n}\) has bidegree at
most \((s,s)\).
\end{lemma}

\begin{proof}
This is the standard subdegree--component correspondence for a cover and
its fibre square; see, for example, the discussion of arithmetic and
geometric monodromy groups and fibre products in \cite[Chapter~3]{volklein1996groups}.
We recall the argument in the present notation.

Let $x_1$ be a root of the polynomial \((f(x)-tx^{q^\ell})/x\in \overline{\mathbb{F}}_{q^n}(t)[x]\), and let \(L\) be the Galois closure of \(\overline{\mathbb{F}}_{q^n}(x_1)/\overline{\mathbb{F}}_{q^n}(t)\). The geometric generic fibre of $\phi$ is the
set of conjugates of \(x_1\) in the Galois extension \(L/\overline{\mathbb{F}}_{q^n}(t)\).
Let $\mathcal{C}$ be an absolutely irreducible component of the plane curve defined by the equation $\phi(X)=\phi(Y)$, and let $x_2$ be a conjugate of $x_1$ such that $(x_1,x_2)$ is a generic point of $\mathcal{C}$. Then the size of the orbit $\mathcal{O}_1=\{(g(x_1),g(x_2))=(x_1,g(x_2))\colon g\in (G_{\rm geom})_{x_1}\}$ of $(x_1,x_2)$ under $(G_{\rm geom})_{x_1}$ is equal to the degree of the projection $\mathcal{C}\to\mathbb{P}^1$ onto the first coordinate, and hence to the degree of $\mathcal{C}$ with respect to $Y$.

The size of $\mathcal{O}_1$ equals the size of the orbit $\mathcal{O}_2=\{(g(x_1),x_2)\colon g\in (G_{\rm geom})_{x_2}\}$ of $(x_1,x_2)$ under $(G_{\rm geom})_{x_2}$; in fact, since $G_{\rm geom}$ is transitive on the geometric generic fibre, the orbit-stabilizer theorem yields \[|\mathcal{O}_1|=\frac{|(G_{\rm geom})_{x_1}|}{|((G_{\rm geom})_{x_1})_{x_2}|}=\frac{|(G_{\rm geom})_{x_2}|}{|((G_{\rm geom})_{x_2})_{x_1}|}=|\mathcal{O}_2|.\] 
Thus, the degree of $\mathcal{C}$ with respect to $X$ equals the degree of $\mathcal{C}$ with respect to $Y$.

An $\mathbb{F}_q$-line $X-\lambda Y=0$ with $\lambda\in\mathbb{F}_q^\ast$ clearly corresponds to the singleton orbit $\{\lambda x_1\}$ of the $\mathbb{F}_q$-linear group $(G_{\rm geom})_{x_1}$.
If we consider components which are irreducible over $\mathbb{F}_{q^n}$ instead of over $\overline{\mathbb{F}}_{q^n}$, we obtain the claim on the orbits of $(G_{\rm arith})_P$.

Finally, note that the equation $\phi(X)=\phi(Y)$ defines the same curve as the equation
\[\frac{X^{q^\ell}f(Y)-Y^{q^\ell}f(X)}{XY}=0,
\]
whose components are the ones of $\mathcal{C}_f$, plus the $q-1$ lines $X-\lambda Y$ for $\lambda\in\mathbb{F}_q^*$.
\end{proof}

\begin{remark}\label{rem:normality-orbits-components}
Let $P$ be a point of a geometric generic fibre $V\setminus\{0\}$ of $\phi$, and let $H$ be a normal subgroup of $G_{\rm geom}$.
Suppose that \(H_P\) has a unique orbit $\mathcal{O}\ne\{P\}$ of a given length $|\mathcal{O}|$.
Then $\mathcal{O}$ is fixed setwise by \((G_{\rm geom})_P\), and $\mathcal{O}$ corresponds to an absolutely irreducible component $\mathcal{C}$ of $\mathcal{C}_f$.
If, in addition, no union of orbits of $H_P$ on $(V\setminus\{0\})\setminus\mathcal{O}$ has size $|\mathcal{O}|$, then $\mathcal{C}$ is defined over $\mathbb{F}_{q^n}$.
\end{remark}

\begin{proof}
    We have $H_P\trianglelefteq(G_{\rm geom})_P$. This implies that $(G_{\rm geom})_P$ acts on the orbits of $H_P$, and hence that $(G_{\rm geom})_P$ fixes $\mathcal{O}$.
    Note that $\mathcal{O}$ is disjoint from $\{\lambda P\colon\lambda\in\mathbb{F}_q^\ast\}$. Indeed, $H_P$ is $\mathbb{F}_q$-linear and fixes $P$, so that $\{\lambda P\}$ is a singleton orbit of $H_P$ for every $\lambda\in\mathbb{F}_q^\ast$; if $q>2$ there are at least two such orbits, whence no orbit of length $1$ is unique and $|\mathcal{O}|>1$, while if $q=2$ then $\{\lambda P\colon\lambda\in\mathbb{F}_q^\ast\}=\{P\}$ and the claim follows from $\mathcal{O}\neq\{P\}$.
    By Lemma \ref{lem:suborbits-components}, the corresponding absolutely irreducible component curve $\mathcal{C}$ is not a line $X-\lambda Y$ with $\lambda\in\mathbb{F}_q^\ast$, and hence $\mathcal{C}$ is a component of $\mathcal{C}_f$.
    Assume now that no union of orbits of $H_P$ on $(V\setminus\{0\})\setminus\mathcal{O}$ has size $|\mathcal{O}|$, then no orbit of $(G_{\rm geom})_P$ on $(V\setminus\{0\})\setminus\mathcal{O}$ has length $|\mathcal{O}|$. Therefore $\mathcal{O}$ is the unique orbit of $(G_{\rm geom})_P$ of length $|\mathcal{O}|$ on $V\setminus\{0\}$.
    Since $(G_{\rm arith})_P$ acts on the orbits of $(G_{\rm geom})_P$ on $V\setminus\{0\}$, this implies that $(G_{\rm arith})_P$ fixes $\mathcal{O}$. The claim then follows from Lemma \ref{lem:suborbits-components}.
\end{proof}

\begin{lemma}\label{lem:hasse-weil-obstruction}
Let \(\mathcal D\) be
an absolutely irreducible component of \(\mathcal C_f\), and suppose that $\mathcal{D}$ is defined over \(\mathbb{F}_{q^n}\).
Then, for all sufficiently large integers \(m\), the curve
\(\mathcal D\) has an affine \(\mathbb F_{q^{nm}}\)-rational point \((x_0,y_0)\)
with
\[
x_0y_0(x_0y_0^q-x_0^qy_0)\neq 0,
\]
and hence \(f\) is not scattered over \(\mathbb F_{q^{nm}}\). In particular, \(f\) is not exceptional scattered.
\end{lemma}

\begin{proof}
Let $\tilde{\mathcal{D}}$ be an $\mathbb{F}_{q^n}$-rational non-singular model of $\mathcal{D}$. The Hasse-Weil bound gives the following estimate on its number of $\mathbb{F}_{q^{nm}}$-rational points:
\[|\tilde{\mathcal D}(\mathbb F_{q^{nm}})|= q^{nm}+O(q^{nm/2}).\]

The points at infinity and the affine points $(a,b)$ with \(a=0\), or \(b=0\), or \(ab^q-a^qb=0\), form a divisor of $\tilde{\mathcal{D}}$ of
bounded degree independent of \(m\); note that, by Lemma \ref{lem:linear-components}, $\mathcal{D}$ is contained in none of the lines $X=0$, $Y=0$, or $X-\lambda Y=0$ with $\lambda\in\mathbb{F}_q^\ast$. Therefore, for all sufficiently large
\(m\), there exists an \(\mathbb F_{q^{nm}}\)-rational point
\((x_0,y_0)\in\mathcal D\) such that $x_0\ne0$, $y_0\ne0$ and $x_0y_0^q-x_0^qy_0\ne0$; since $(x_0,y_0)\in\mathcal{C}_f$, $f$ is not scattered over $\mathbb{F}_{q^{nm}}$ by Remark \ref{rem:scat}.
In particular, \(f\) is not exceptional scattered.
\end{proof}

\begin{lemma}\label{lem:branch-degree-bound}
Let \(F(U,V)\in\overline{\mathbb F}_q[U,V]\setminus
\overline{\mathbb F}_q\), with \(F(0,0)=0\), and let
\(\mathcal F:F(U,V)=0\).
Assume that the Newton polygon of \(F\) has a unique compact lower edge, with endpoints \((A,0)\) and \((0,B)\), where \(0<A<B\). In other words, assume that the monomials \(U^A\) and \(V^B\) occur in \(F\), with \(0<A<B\), and that
\(
Bi+Aj\geq AB
\)
for every \((i,j)\) in the support of \(F\), with equality only when \((i,j)\) lies on the segment joining \((A,0)\) and \((0,B)\).
If \(\mathcal D\) is an absolutely irreducible component of
\(\mathcal F\) passing through the origin, then, for every branch $\gamma$ of $\mathcal{D}$ centered at the origin, the orders $\alpha$ and $\beta$ of $U$ and $V$ along $\gamma$ satisfy
\[
A\alpha=B\beta,\qquad \alpha\geq \frac{B}{\gcd(A,B)}\,;
\]
in particular
\[
\deg(\mathcal D)\geq \alpha\geq \left\lceil \frac{B}{A}\right\rceil.
\]
\end{lemma}
\begin{proof}
Let $\gamma$ be a branch of $\mathcal{D}$ centered at the origin, and let $U$ and $V$ have order respectively $\alpha$ and $\beta$ along $\gamma$. Since \(\gamma\) is centered at the origin, we have that $\alpha$ and $\beta$ are positive.
The monomial \(U^iV^j\) has order \(i\alpha+j\beta\) along the branch $\gamma$.
Since \(F\) vanishes identically along \(\gamma\), the minimum of \(i\alpha+j\beta\), over all monomials \(U^iV^j\) occurring in \(F\) must be attained at least twice, say for $(i,j)=(i_1,j_1)$ and $(i,j)=(i_2,j_2)$.
By the assumption, the two distinct points \((i_1,j_1)\) and \((i_2,j_2)\) lie on the segment joining \((A,0)\) and \((0,B)\), so that $(i_1-i_2,j_1-j_2)=c(-A,B)$ for some \(c\neq0\). Also, \(i_1\alpha+j_1\beta=i_2\alpha+j_2\beta\), and hence
\(
0=(i_1-i_2)\alpha+(j_1-j_2)\beta
=c(-A\alpha+B\beta),
\)
so that $A\alpha=B\beta$.
This implies $\frac{A}{s}\alpha=\frac{B}{s}\beta$, where \(s=\gcd(A,B)\).
Since $\gcd\left(\frac{A}{s},\frac{B}{s}\right)=1$, this equality yields that $\frac{B}{s}$ is a divisor of $\alpha$, and in particular $\frac{B}{s}\leq \alpha$. Moreover, the intersection multiplicity $I_\gamma(\mathcal D,U=0)=\alpha$ of $\gamma$ with the line $U=0$ is upper bounded by $\deg(\mathcal{D})$, by B\'ezout's theorem. Thus $\frac{B}{s}\leq\deg(\mathcal{D})$. Since $s\leq A$, this implies $\frac{B}{A}\leq\deg(\mathcal{D})$, and the claim follows.
\end{proof}

\section{The adjoint shift}\label{sec:shift}

Let
\[
f(X)=\sum_{j\in J}a_jX^{q^j}\in\mathbb F_{q^n}[X],
\]
with $a_j\ne0$ for all $j\in J$, be an $\ell$-normalized $q$-linearized polynomial of $q$-degree $k<n$, and define $d=\max\{\ell,k\}<n$.
We describe a tool which will allow us to restrict to $\ell\leq d/2$ without loss of generality in the search for exceptional scattered polynomials of index $\ell$.

\begin{definition}
    The adjoint shift of $f$ is the $q$-polynomial
    \[
f^\star(X)=\displaystyle{\sum_{j\in J}a_j^{q^{d-j}}X^{q^{d-j}}}\in\mathbb{F}_{q^n}[X].
    \]
\end{definition}

\begin{remark}\label{rem:scal}
    It is easily seen that, since $f(X)$ is $\ell$-normalized, the polynomial $f^{\star}$ is $(d-\ell)$-normalized after multiplying it by a suitable nonzero scalar (namely the inverse of $a_{\min J}^{q^{d-\min J}}$).
\end{remark}

\begin{lemma}\label{lem:adjoint-shift}
If \(f\) is scattered of index $\ell$ over an extension $\mathbb{F}_{q^N}$ of $\mathbb{F}_{q^n}$, then 
$f^\star$ is scattered of index $d-\ell$ over $\mathbb{F}_{q^N}$.
In particular, if $f$ is exceptional scattered of index $\ell$, then $f^\star$ is exceptional scattered of index $d-\ell$.
\end{lemma}

\begin{proof}
Let \(N\) be a multiple of $n$ such that \(f\) is scattered of index $\ell$ over \(\mathbb F_{q^N}\). Since
\(d<n\leq N\), all exponents of $X$ in $f(X)$ and $X^{q^\ell}$ can be read modulo \(N\) without
ambiguity. For every \(\lambda\in\mathbb F_{q^N}\) define
\[
L_\lambda(X)=f(X)-\lambda X^{q^\ell}\in\mathbb{F}_{q^N}[X];
\]
the scatteredness condition says that $L_\lambda$ has kernel of dimension at most one as an $\mathbb{F}_q$-linear map over $\mathbb{F}_{q^N}$, for all $\lambda\in\mathbb{F}_{q^N}$.
Consider the adjoint $\widehat{L_\lambda}$ of $L_\lambda$ with respect to the trace inner product
\[
(x,y)\in\mathbb{F}_{q^N}\times\mathbb{F}_{q^N}\mapsto \Tr_{\mathbb F_{q^N}/\mathbb F_q}(xy)\in\mathbb{F}_q,
\]
which is
\[
\widehat{L_\lambda}(X)
=
\sum_{j\in J}a_j^{q^{N-j}}X^{q^{N-j}}
-
\lambda^{q^{N-\ell}}X^{q^{N-\ell}}.
\]
Since $L_\lambda$ and its adjoint $\widehat{L_\lambda}$ have the same rank as $\mathbb{F}_q$-linear map over $\mathbb{F}_{q^N}$, they also have the same kernel dimension, which is at most one.
Now consider the $q$-linearized polynomial
\[
F_\lambda(X):=(\widehat{L_\lambda}(X))^{q^d}
=\sum_{j\in J}a_j^{q^{N-j+d}}X^{q^{N-j+d}}
-
\lambda^{q^{N-\ell+d}}X^{q^{N-\ell+d}}.
\]
Since the Frobenius map $Z\mapsto Z^{q^d}$ is an automorphism of $\mathbb{F}_{q^N}$, $F_\lambda(X)$ has the same roots as $\widehat{L_\lambda}(X)$ in $\mathbb{F}_{q^N}$, which are either one or $q$.
Since $a_j\in\mathbb{F}_{q^n}\subseteq\mathbb{F}_{q^N}$, we have $a_j^{q^{N-j+d}}=a_j^{q^{d-j}}$. Moreover, since we are interested in the roots in $\mathbb{F}_{q^N}$, we reduce the exponents in $F_\lambda(X)$ modulo $N$. In this way we obtain that the polynomial
\[
f^\star(X)-\lambda^{q^{N-\ell+d}}X^{q^{d-\ell}}
\]
has at most $q$ roots in $\mathbb{F}_{q^N}$ for all $\lambda\in\mathbb{F}_{q^N}$. As the map $\lambda\mapsto \lambda^{q^{N-\ell+d}}$ is a permutation of $\mathbb{F}_{q^N}$, also the polynomial
\[
f^\star(X)-\mu X^{q^{d-\ell}}
\]
has at most $q$ roots in $\mathbb{F}_{q^N}$ for all $\mu\in\mathbb{F}_{q^N}$, that is, $f^\star$ is scattered of index $d-\ell$ over $\mathbb{F}_{q^N}$.
If $f$ is exceptional scattered of index $\ell$, this argument works for infinitely many extensions $\mathbb{F}_{q^N}$ of $\mathbb{F}_{q^n}$, and hence $f^\star$ is exceptional scattered of index $d-\ell$.
\end{proof}

\section{The non-\texorpdfstring{\(\mathrm{SL}(2,Q)\)}{SL(2,Q)} Hering alternatives}\label{sec:non-hering}

In this section we consider the infinite Hering alternatives in Theorem \ref{th:hering_here} other than the two-dimensional special linear case. The latter is treated in
Section~\ref{sec:SL2}.
We keep the notation of the previous sections.
In particular, $V$ is the $d$-dimensional $\mathbb{F}_q$-space given by the roots of $f(x)-tx^{q^\ell}$, and $G_{\rm arith}$ acts on $V$ as a subgroup of $\Gamma L_q(e,q^{d/e})$ in its natural action on $\mathbb{F}_{q^{d/e}}^e$, for some divisor $e$ of $d$ that depends on the proposition.
For simplicity, we identify $V$ with $\mathbb{F}_{q^{d/e}}^e$.

\begin{proposition}\label{prop:one-dimensional-case}
Assume that $f$ is exceptional scattered and
\[
\{1\}={\rm SL}(1,q^d) \trianglelefteq G_{\rm geom} \trianglelefteq G_{\rm arith}\leq \Gamma L_q(1,q^d).
\]
Then $f$ is a monomial of pseudoregulus type.
\end{proposition}

\begin{proof}
    This is part of Theorem 8 in \cite{bartoli2022towards}.
\end{proof}

\begin{proposition}\label{prop:SL-e-geq-3}
Assume that
\[
{\rm SL}(e,Q) \trianglelefteq G_{\rm geom} \trianglelefteq G_{\rm arith}\leq \Gamma L_q(e,Q), \qquad Q=q^{d/e},
\]
with \(e\mid d\) and \(e\geq 3\). Then \(f\) is not exceptional scattered.
\end{proposition}

\begin{proof}
Recall that \({\rm SL}(e,Q)\) acts transitively in its natural action on the nonzero vectors of the $\mathbb{F}_Q$-space \(V\). Fix a vector \(P\in V\setminus\{0\}\). Since \(e\geq3\), \({\rm SL}(e,Q)\) is transitive on ordered pairs of $\mathbb{F}_Q$-linearly independent vectors. Hence the stabilizer \({\rm SL}(e,Q)_P\) is transitive on
\(V\setminus\langle P\rangle\), where $\langle P\rangle$ is the $\mathbb{F}_Q$-subspace spanned by $P$, and the orbits of \({\rm SL}(e,Q)_P\) on \(V\setminus\{0\}\) are:
\begin{itemize}
    \item \(Q-1\) singleton orbits, namely \(\{cP\}\) with
    \(c\in\mathbb F_Q^\ast\);
    \item one orbit $\mathcal{O}$ of length \(Q^e-Q\), namely \(V\setminus\langle P\rangle\).
\end{itemize}
We now apply Remark \ref{rem:normality-orbits-components} to the normal subgroup $H={\rm SL}(e,Q)$ of $G_{\rm geom}$; note that $\mathcal{O}$ is the unique orbit of $H_P$ of its length, and that the union of all the remaining orbits has size $Q-1<Q^e-Q=|\mathcal{O}|$.
This yields that $\mathcal{O}$ is an orbit under $(G_{\rm geom})_P$ and corresponds to an absolutely irreducible component $\mathcal{C}$ of $\mathcal{C}_f$, which is defined over $\mathbb{F}_{q^n}$.
Therefore, by Lemma~\ref{lem:hasse-weil-obstruction}, $f$ is not exceptional scattered.
\end{proof}

\begin{proposition}\label{prop:symplectic}
Assume that
\[
{\rm Sp}(e,Q) \trianglelefteq G_{\rm geom}
\trianglelefteq G_{\rm arith}\leq \Gamma L_q(e,Q),
\qquad Q=q^{d/e},
\]
where \(e\mid d\), \(e\geq4\), and \(e\) is even. Then \(f\) is not
exceptional scattered.
\end{proposition}

\begin{proof}
Recall that \({\rm Sp}(e,Q)\) acts transitively in its natural action on the nonzero vectors of the $\mathbb{F}_Q$-space $V$, which is equipped with the alternating bilinear form $\omega$ preserved by \({\rm Sp}(e,Q)\).
Fix a vector \(P\in V\setminus\{0\}\). The stabilizer \({\rm Sp}(e,Q)_P\) has the following orbits on \(V\setminus\{0\}\):
\begin{itemize}
    \item \(Q-1\) singleton orbits, namely \(\{cP\}\) with
    \(c\in\mathbb F_Q^\ast\);
    \item one orbit of length \(Q^{e-1}-Q\), namely $\mathcal{O}=P^\perp\setminus\langle P\rangle$;
    \item \(Q-1\) orbits of length \(Q^{e-1}\), namely the sets $\{v\in V\colon\omega(P,v)=c\}$ with $c\in\mathbb F_Q^\ast$.
\end{itemize}
The transitivity on \(P^\perp\setminus\langle P\rangle\) follows from Witt's extension theorem for symplectic spaces (see e.g. \cite[Chapter~3]{taylor1992geometry}), the remaining orbits are determined by the value of \(\omega(P,v)\).

We now apply Remark \ref{rem:normality-orbits-components} to the normal subgroup $H={\rm Sp}(e,Q)$ of $G_{\rm geom}$; note that $\mathcal{O}$ is the unique orbit of $H_P$ of its length and that, since $e\geq4$, any union of the remaining orbits has size $a+bQ^{e-1}$ with $0\leq a\leq Q-1$ and $0\leq b\leq Q-1$, which equals $Q^{e-1}-Q$ neither for $b=0$ (as $a\leq Q-1<Q^{e-1}-Q$) nor for $b\geq1$ (as $a+bQ^{e-1}\geq Q^{e-1}>Q^{e-1}-Q$). This yields that $\mathcal{O}$ is an orbit under $(G_{\rm geom})_P$ and corresponds to an absolutely irreducible component $\mathcal{C}$ of $\mathcal{C}_f$, which is defined over $\mathbb{F}_{q^n}$.
Therefore, by Lemma~\ref{lem:hasse-weil-obstruction}, $f$ is not exceptional scattered.
\end{proof}

\begin{proposition}\label{prop:G2}
Assume that
\[
G_2(Q)^\prime\trianglelefteq G_{\rm geom}
\trianglelefteq G_{\rm arith}\leq \Gamma L_q(6,Q),
\qquad Q=q^{d/6},
\]
where \(q\) is even and \(6\mid d\). Then \(f\) is not exceptional
scattered.
\end{proposition}

\begin{proof}
Recall that $G_2(Q)^\prime$ acts transitively on the nonzero vectors of the $6$-dimensional $\mathbb{F}_Q$-space $V$, which is endowed with a symplectic bilinear form; such action is described by Wilson in \cite[Sections 4.3 and 4.4]{WilsonFSG}.
Fix a vector $P\in V\setminus\{0\}$.
We will show that $G_2(Q)^\prime$ has an orbit $\mathcal{O}\ne\{P\}$ such that no union of orbits of $G_2(Q)^\prime$ on $(V\setminus\{0\})\setminus\mathcal{O}$ has size $|\mathcal{O}|$; once this is proved, the claim follows from Remark \ref{rem:normality-orbits-components} and Lemma \ref{lem:hasse-weil-obstruction}.

First, consider \(Q=2\).
Then \cite[Section 4.4.4]{WilsonFSG} proves that \(G_2(2)\cong PSU_3(3):2\) is a split extension of \(G_2(2)'\cong PSU_3(3)\), and provides an equivalent action of $G_2(2)$ on $V$; by direct computation with MAGMA \cite{magma} on such action, the stabilizer $(G_2(2)')_P$ of $P$ in $G_2(2)'$ acts on the \(2^6-1=63\) nonzero vectors of $V$ with five orbits of length $1,6,16,16,24$.
Thus, the orbit $\mathcal{O}$ of length $24$ cannot have the same size as the union of other orbits of $G_2(2)'$.
The claim follows.

From now on, assume \(Q>2\). In this case \(G_2(Q)^\prime=G_2(Q)\). We use Wilson's description 
\cite[Section~4.3]{WilsonFSG} of $G_2(Q)$ as the automorphism group of the octonion $\mathbb{F}_Q$-algebra generated by a symplectic basis $\{x_1,\ldots,x_8\}$ whose multiplication table is given in \cite[Section 4.3.4]{WilsonFSG}.
As described in \cite[Section 4.3.7]{WilsonFSG}, the automorphism group $G_2(Q)$ induces a primitive action on the $(Q^6-1)/(Q-1)$ projective points whose representatives are perpendicular to $1$. In this primitive action, the one-point stabilizer has exactly four orbits, of lengths
\[
1,\quad Q(Q+1),\quad Q^3(Q+1),\quad Q^5;
\]
if the point is $\langle x_1\rangle$, the representatives of such orbits are respectively $\langle x_1\rangle$, $\langle x_2\rangle$, $\langle x_7\rangle$, and $\langle x_8\rangle$.

We want to study the orbits of $G_2(Q)_P$ on the $Q^6-1$ nonzero vectors; by transitivity, we can choose $P=x_1$. By $\mathbb{F}_Q$-linearity, $G_2(Q)_{x_1}$ has $Q-1$ singleton orbits $\{c x_1\}$ with $c\in\mathbb{F}_Q^\ast$. In the projective action, consider the maximally split torus $T$ of the maximal parabolic subgroup $G_2(Q)_{\langle x_1\rangle}$; in the basis $(x_1,\ldots,x_8)$, it is
\[
T:=\left\{\tau_{\lambda,\mu}:=\operatorname{diag}(\lambda,\mu,\lambda\mu^{-1},1,1,
\lambda^{-1}\mu,\mu^{-1},\lambda^{-1})\;\colon\; \lambda,\mu\in\mathbb{F}_Q^\ast\right\}\leq G_2(Q)_{\langle x_1\rangle};
\]
see \cite[Section~4.3.5, Eq.~(4.29)]{WilsonFSG}. We use the notation $\tau_{\lambda,\mu}\in G_2(Q)$ for both the vectorial and the projective action. Thus, $\tau_{\lambda,\mu}$ fixes $x_1$ if and only if $\lambda=1$. Clearly, $T_{x_1}=\left\{\tau_{1,\mu}\;\colon\;\mu\in\mathbb{F}_Q^\ast\right\}\leq G_2(Q)_{x_1}$ acts transitively by $x_2\mapsto \mu x_2$ on the $Q-1$ representatives of $\langle x_2\rangle$, and acts transitively by $x_7\mapsto \mu^{-1}x_7$ on the $Q-1$ representatives of $\langle x_7\rangle$. Therefore, the projective orbit of length $Q(Q+1)$ under $G_2(Q)_{\langle x_1\rangle}$ is induced by a unique vectorial orbit of length $Q(Q+1)(Q-1)=Q^3-Q$ under $G_2(Q)_{x_1}$, and the projective orbit of length $Q^3(Q+1)$ under $G_2(Q)_{\langle x_1\rangle}$ is induced by a unique vectorial orbit $\mathcal{O}$ of length $Q^3(Q+1)(Q-1)=Q^5-Q^3$ under $G_2(Q)_{x_1}$. Finally, every vectorial orbit under $G_2(Q)_{x_1}$ inducing the projective orbit of length $Q^5$ has length at least $Q^5$.

To sum up, $G_2(Q)_P=G_2(Q)_{x_1}$ has on $V\setminus\{0\}$ exactly $Q-1$ singleton orbits $\{cx_1\}$ with $c\in\mathbb{F}_Q^\ast$, one orbit of length $Q^3-Q$, one orbit $\mathcal{O}$ of length $Q^5-Q^3$, and some orbits of lengths at least $Q^5>|\mathcal{O}|$. Since the union of all the orbits other than $\mathcal{O}$ and those of length at least $Q^5$ has size $(Q-1)+(Q^3-Q)=Q^3-1<Q^5-Q^3$, the number $|\mathcal{O}|$ differs from the size of any union of orbits of $G_2(Q)_P$ on $(V\setminus\{0\})\setminus\mathcal{O}$, and the claim follows.
\end{proof}

\section{The \texorpdfstring{\(\mathrm{SL}(2,Q)\)}{SL(2,Q)} alternative}\label{sec:SL2}

Keeping all the notation of the previous sections, we now treat the remaining infinite Hering alternative in Theorem \ref{th:hering_here}, namely
\[
{\rm SL}(2,Q)\trianglelefteq G_{\rm geom}
\trianglelefteq G_{\rm arith}\leq \Gamma L_q(2,Q),
\qquad
Q=q^{d/2}.
\]
Consider the $d$-dimensional $\mathbb{F}_q$-space $V$, which is here a $2$-dimensional space over a field of order $Q$ containing $\mathbb{F}_q$.
As in Section \ref{sec:non-hering}, we identify $V$ with  $\mathbb{F}_Q^2$, and the action of $\Gamma L_q(2,Q)$ on $V$ with its natural action on $\mathbb{F}_Q^2$.
We fix a point $P\in V\setminus\{0\}$ in the geometric generic fibre of the cover $\phi:\mathbb{P}^1\to\mathbb{P}^1$, $X\mapsto f(X)/X^{q^\ell}$. By transitivity, we can assume $P=(1,0)$.

The main point of this section is to prove that the scalar block
\(
\langle P\rangle_{\mathbb{F}_Q}=\mathbb F_Q P
\)
cannot support nontrivial orbits under elements in $(G_{\rm geom})_P\setminus {\rm GL}(2,Q)$. This will force many components of the scatteredness curve to 
be linear components, 
which will lead to the LP shape.

\begin{lemma}\label{lem:nonlinear-components-large-SL2}
Assume that \(d=2r\) and \(0<\ell\le r\), and also that $(q,r)\ne(2,1)$ and $(q,r)\ne(2,2)$. 
Let $\mathcal{D}$ be an absolutely irreducible component of $\mathcal{C}_f$ whose degrees with respect to $X$ and $Y$ are both at most $r$. Then $\mathcal{D}$ is a line.
\end{lemma}


\begin{proof}
Suppose that \(\mathcal D\) is not a line. We show that one of the two degrees of $\mathcal{D}$, with respect to $X$ or $Y$, is larger than $r$.

Let $a$ and $b$ be the degrees of $\mathcal{D}$ with respect to $X$ and to $Y$ respectively, and regard $\mathcal{D}$ as a curve of bidegree $(a,b)$ in $\mathbb{P}^1\times\mathbb{P}^1$ with affine coordinates $(x,y)$; recall that two curves of bidegrees $(a,b)$ and $(a',b')$ in $\mathbb{P}^1\times\mathbb{P}^1$ meet in $ab'+a'b$ points, counted with multiplicity. Since $\mathcal{D}$ is a projective plane curve, it has at least one branch centered at a point at infinity.

First suppose that $\gamma$ is a branch of $\mathcal{D}$ centered at the point at infinity \((X:Y:T)=(1:0:0)\). In the affine
chart \(X=1\), the numerator of the equation \eqref{eq:curve} defining $\mathcal{C}_f$ has local expansion
\[
\left(\sum_{j\in J} a_jT^{q^d-q^j}Y^{q^j}\right) - \left(Y^{q^\ell}\sum_{j\in J} a_jT^{q^d-q^j}\right),
\]
and the local factor of the denominator at this point is \(Y\).
After division by such factor, the two extreme pure terms are $a_0T^{q^d-1}$ and $-a_dY^{q^\ell-1}$ (recall that $f$ is $\ell$-normalized with $d>\ell>0$, and hence $d\in J$ and $0\in J$).
More precisely, the support of the resulting local equation, in the plane of the exponents of $(Y,T)$, consists of the points $(q^j-1,q^d-q^j)$ and $(q^\ell-1,q^d-q^j)$ with $j\in J$. Putting $A=q^\ell-1$ and $B=q^d-1$, a direct computation gives
\[
B(q^j-1)+A(q^d-q^j)-AB=(q^j-1)(q^d-q^\ell)\geq0,\qquad
B(q^\ell-1)+A(q^d-q^j)-AB=A(q^d-q^j)\geq0,
\]
with equality if and only if $j=0$ and $j=d$ respectively. Hence the Newton polygon of the local equation has a unique compact lower edge, with endpoints $(A,0)$ and $(0,B)$, and $0<A<B$. Let $\alpha$ and $\beta$ be the orders of $Y$ and of $T$ along $\gamma$; by Lemma \ref{lem:branch-degree-bound}, $A\alpha=B\beta$ and hence
\[
\alpha-\beta=\beta\,\frac{B-A}{A}\;\geq\;\frac{q^d-q^\ell}{q^\ell-1}\;\geq\;\frac{q^{2r}-q^{r}}{q^{r}-1}=q^{r}>r.
\]
On the other hand, in the chart $X=1$ one has $x=1/T$ and $y=Y/T$, so that ${\rm ord}_\gamma(y)=\alpha-\beta>0$ and $\gamma$ is centered at the point $(x,y)=(\infty,0)$ of $\mathbb{P}^1\times\mathbb{P}^1$. The curve $y=0$ has bidegree $(0,1)$, it is not a component of $\mathcal{C}_f$ by Lemma \ref{lem:linear-components}, and its intersection multiplicity with $\gamma$ equals ${\rm ord}_\gamma(y)=\alpha-\beta$. By B\'ezout's theorem in $\mathbb{P}^1\times\mathbb{P}^1$, $\alpha-\beta\leq a\cdot1+0\cdot b=a$. Therefore $a>r$, which proves the claim.
An analogous argument applies when $\gamma$ is centered at the point at infinity \((0:1:0)\), and yields $b>r$.

From now on we may assume that no branch of $\mathcal{D}$ is centered at $(1:0:0)$ or at $(0:1:0)$, so that every branch at infinity of $\mathcal{D}$ is centered at a point $(1:\xi:0)$ with $\xi\ne0$.
In the affine chart $X=1$, after the translation taking $(1:\xi:0)$ to the origin, the local expansion of the numerator in the equation \eqref{eq:curve} is
\begin{equation}\label{eq:exp}
\left(\sum_{j\in J} a_jT^{q^d-q^j}Y^{q^j}\right) - \left(Y^{q^\ell}\sum_{j\in J} a_jT^{q^d-q^j}\right)+\sum_{j\in J} a_j\left(\xi^{q^j}-\xi^{q^\ell}\right)T^{q^d-q^j}.
\end{equation}

Let $\gamma$ be a branch of $\mathcal{D}$ centered at $(1:\xi:0)$ with $\xi\neq0$, and let $\alpha$ and $\beta$ be the orders along $\gamma$ of the local coordinates $Y$ and $T$. Since $x=1/T$ and $1/y=T/(Y+\xi)$ both have order $\beta$ along $\gamma$, the branch $\gamma$ is centered at the point $(x,y)=(\infty,\infty)$ of $\mathbb{P}^1\times\mathbb{P}^1$. In the local coordinates $u=1/x$ and $v=1/y$ at $(\infty,\infty)$, the curve $y=\xi x$, of bidegree $(1,1)$, has equation $u-\xi v=0$, and
\[
u-\xi v=T-\frac{\xi T}{Y+\xi}=\frac{TY}{Y+\xi}
\]
has order $\alpha+\beta$ along $\gamma$; if instead $\gamma'$ is a branch of $\mathcal{D}$ centered at $(1:\xi':0)$ with $\xi'\neq\xi$, the same function has order $\beta'={\rm ord}_{\gamma'}(T)$ along $\gamma'$. By our assumption, the branches of $\mathcal{D}$ lying over $y=\infty$ are exactly the branches of $\mathcal{D}$ at infinity, so that $\sum_{\gamma'}\beta_{\gamma'}=a$, the degree of the projection of $\mathcal{D}$ onto the $y$-coordinate. B\'ezout's theorem in $\mathbb{P}^1\times\mathbb{P}^1$ then gives
\[
a+b\;=\;a\cdot 1+1\cdot b\;\geq\;(\alpha+\beta)+\sum_{\gamma'\neq\gamma}\beta_{\gamma'}\;=\;\alpha+\sum_{\gamma'}\beta_{\gamma'}\;=\;\alpha+a,
\]
that is, $\alpha\leq b$. Hence it is enough to prove that $\alpha>r$.

Assume first that \(\xi^{q^j}-\xi^{q^\ell}=0\) for all \(j\in J\). Then the third summand in Equation \eqref{eq:exp} vanishes identically, so that \eqref{eq:exp} is divisible by $Y$ and has exactly the same shape as the one at the point $(1:0:0)$. As $\mathcal{D}$ is not the line $Y=\xi X$, the branch $\gamma$ lies on the curve obtained after dividing by $Y$, and the same computation as above gives
\[
\alpha\;\geq\;\frac{B}{A}=\frac{q^d-1}{q^\ell-1}\;\geq\;\frac{q^{2r}-1}{q^r-1}=q^r+1>r.
\]
Assume now that $\xi^{q^{j}}-\xi^{q^\ell}\ne0$ for some $j\in J$. Since $\gamma$ is centered at the origin, the constant term of \eqref{eq:exp}, which is $a_d\left(\xi^{q^d}-\xi^{q^\ell}\right)$, vanishes; hence $\xi^{q^d}=\xi^{q^\ell}$, and we have
\[
\tilde{j}:=\max\{j\in J\colon \xi^{q^j}\neq\xi^{q^\ell}\}<d.
\]
Such $\tilde{j}$ gives in \eqref{eq:exp} the pure term $a_{\tilde j}(\xi^{q^{\tilde j}}-\xi^{q^\ell})T^{q^d-q^{\tilde j}}$,
while $j=d$ gives in \eqref{eq:exp} the pure term $-a_d Y^{q^\ell}$. 
Putting $A=q^\ell$ and $B=q^d-q^{\tilde{j}}$, the support points $(0,q^d-q^j)$ (only for those $j$ with $\xi^{q^j}\neq\xi^{q^\ell}$, hence with $j\leq\tilde{j}$), $(q^\ell,q^d-q^j)$ and $(q^j,q^d-q^j)$ of \eqref{eq:exp} satisfy
\[
A(q^d-q^j)-AB=A\left(q^{\tilde{j}}-q^{j}\right)\geq0,\qquad
Bq^\ell+A(q^d-q^j)-AB=A(q^d-q^j)\geq0,
\]
\[
Bq^{j}+A(q^d-q^j)-AB=q^{j}\left(q^d-q^\ell\right)-q^{\tilde{j}}\left(q^{j}-q^{\ell}\right)>0,
\]
with equality only at the two endpoints $(A,0)$ and $(0,B)$; for the last inequality, note that it is trivial for $j\leq\ell$, while for $j>\ell$ one has \[q^{j}(q^d-q^\ell)\geq q^{j}q^{d-1}(q-1)\geq q^{j}q^{d-1}>q^{d-1}(q^{j}-q^\ell)\geq q^{\tilde{j}}(q^{j}-q^\ell).\]
Moreover $A<B$, since $q^d-q^{\tilde{j}}\geq q^{d-1}(q-1)
>q^{\ell}$ (as $\ell\leq r<d-1$ when $r\geq2$, and $q^{d-1}(q-1)=q(q-1)>q^{\ell}$ when $r=1$ and $q>2$). Hence the Newton polygon of \eqref{eq:exp} has a unique compact lower edge with endpoints $(A,0)$ and $(0,B)$, and Lemma \ref{lem:branch-degree-bound} gives $A\alpha=B\beta$, whence
\[
\alpha\;\geq\;\frac{q^d-q^{\tilde j}}{q^{\ell}}\;\geq\;\frac{q^d-q^{d-1}}{q^\ell}=q^{d-1-\ell}(q-1)\;\geq\; q^{r-1}(q-1).
\]
For \((q,r)\neq(2,1),(2,2)\), this number is strictly larger than \(r\). 
This proves the claim.
\end{proof}

\begin{remark}
    For the purposes of the main classification Theorem \ref{th:main-reduction}, the cases which are not covered in Lemma \ref{lem:nonlinear-components-large-SL2} are easily dealt with separately. In fact, if $(q,r)=(2,1)$, then $q=2$, $\ell=1$ and $d=2$; this was solved in \cite{MR3812212}. If $(q,r)=(2,2)$, then $q=2$, $1\leq\ell\leq2$ and $d=4$; the case with $\ell=1$ was solved in \cite{MR3812212}, while the case $\ell=2$ will be solved in Section \ref{sec:sporadic} below.
\end{remark}

We next analyze the stabilizer $(G_{\rm geom})_P$ of \(P\) in $G_{\rm geom}$. Let
\[
\pi:\Gamma L_q(2,Q)={\rm GL}(2,Q)\rtimes\operatorname{Gal}(\mathbb F_Q/\mathbb F_q) \longrightarrow \operatorname{Gal}(\mathbb F_Q/\mathbb F_q)
\]
be the natural projection onto the semilinear part.

\begin{lemma}\label{lem:SL2-stabilizer-semilinear-part}
We have $\pi((G_{\rm geom})_P)=\pi(G_{\rm geom})$.
Moreover, the orbits of $(G_{\rm geom})_P$ on $\mathbb{F}_Q^\ast P$ 
correspond one-to-one to the orbits of $\pi((G_{\rm geom})_P)$ on $\mathbb F_Q^\ast$, 
with corresponding orbits having the same length.
Analogously, the orbits of $(G_{\rm arith})_P$ on $\mathbb{F}_Q^\ast P$
correspond one-to-one to the orbits of $\pi((G_{\rm arith})_P)$ on $\mathbb F_Q^\ast$, with corresponding orbits having the same length.
\end{lemma}

\begin{proof}
Let \(g\in G_{\rm geom}\) and $\sigma=\pi(g)$. 
Since \(g(P)\in V\setminus\{0\}\) and \({\rm SL}(2,Q)\le G_{\rm geom}\) is transitive on \(V\setminus\{0\}\), there exists \(h\in {\rm SL}(2,Q)\) such that $hg(P)=P$.
Thus \(hg\in (G_{\rm geom})_P\), and \(\pi(hg)=\pi(g)=\sigma\).
This proves the first claim $\pi((G_{\rm geom})_P)=\pi(G_{\rm geom})$.

Now take an element \(g=\alpha\sigma\in (G_{\rm geom})_P\) with $\alpha\in{\rm GL}(2,Q)$ and $\sigma\in{\rm Gal}(\mathbb{F}_Q/\mathbb{F}_q)$. Since \(P=(1,0)\) has coordinates
in \(\mathbb F_q\), we have \(\sigma(P)=P\). Thus, from \(g(P)=P\)
we obtain $\alpha(P)=P$. 
Hence, for every \(c\in\mathbb F_Q^\ast\), we have $g(cP)=\alpha(\sigma(c)P)=\sigma(c)\alpha(P)=\sigma(c)P$. 
Therefore the orbits of \((G_{\rm geom})_P\) on the scalar block \(\mathbb F_Q^\ast P\) correspond, and with the same length, to the orbits of $\pi((G_{\rm geom})_P)\leq{\rm Gal}(\mathbb{F}_Q/\mathbb{F}_q)$ on $\mathbb{F}_Q^\ast$. 
The same argument of this paragraph can be applied to $G_{\rm arith}$ instead of $G_{\rm geom}$.
The claim is then proved.
\end{proof}

We deduce that the geometric point stabilizer has trivial semilinear part.

\begin{lemma}\label{lem:SL2-semilinear-part-trivial}
Assume that \(d=2r\) and \(0<\ell\le r\), and also that $(q,r)\ne(2,1)$, $(q,r)\ne(2,2)$. If
\[
{\rm SL}(2,Q)\trianglelefteq G_{\rm geom}
\trianglelefteq G_{\rm arith}\leq \Gamma L_q(2,Q),
\qquad Q=q^r,
\]
then
$(G_{\rm geom})_P\leq{\rm GL}(2,Q)$.  
Consequently, every element of $\mathbb F_Q^\ast P$ 
is a singleton orbit of \((G_{\rm geom})_P\).
\end{lemma}

\begin{proof}
Suppose by contradiction that $(G_{\rm geom})_P\not\leq{\rm GL}(2,Q)$, that is, \(\pi((G_{\rm geom})_P)\ne\{1\}\). Then there exists \(c\in\mathbb F_Q\setminus\mathbb F_q \) whose orbit under $\pi((G_{\rm geom})_P)$ has length \(s>1 \).
Since $\left|\pi\left((G_{\rm geom})_P\right)\right|\leq r$, we have \( s\le \left|\pi\left((G_{\rm geom})_P\right)\right|\le r\).
By Lemma~\ref{lem:SL2-stabilizer-semilinear-part}, the orbit $\mathcal{O}$ of \(cP\) under
\((G_{\rm geom})_P\) has the same length \(s\).
Note that $\mathcal{O}$ consists of elements $c'P$ with $c'\notin\mathbb{F}_q$, so that $\mathcal{O}$ is none of the $q-1$ singleton suborbits $\{\lambda P\}$ with $\lambda\in\mathbb{F}_q^\ast$.
Let \(\mathcal{D}\) be the absolutely irreducible component of \(\mathcal C_f\)
corresponding to $\mathcal{O}$.
By Lemma~\ref{lem:suborbits-components}, the degree of $\mathcal{D}$ with respect to $X$ and the degree of $\mathcal{D}$ with respect to $Y$ are both equal to $s$.
Thus \(\mathcal{D}\) has bidegree \((s,s)\), with \( 1<s\le r\).
By Lemma~\ref{lem:nonlinear-components-large-SL2}, 
$\mathcal{D}$ is a line. 
But a line has bidegree \((1,1)\), contradicting \(s>1\). Hence, $\pi((G_{\rm geom})_P)=\{1\}$.
The final assertion follows immediately from
Lemma~\ref{lem:SL2-stabilizer-semilinear-part}.
\end{proof}

We can now extract the arithmetic information on the support of \(f\).

\begin{lemma}\label{lem:SL2-forces-large-h}
Assume that \(d=2r\) and \(0<\ell\le r\), and also that $(q,r)\ne(2,1)$, $(q,r)\ne(2,2)$. If
\[
{\rm SL}(2,Q)\trianglelefteq G_{\rm geom}
\trianglelefteq G_{\rm arith}\leq \Gamma L_q(2,Q),
\qquad Q=q^r,
\]
then $h(f,\ell)\geq r$.
\end{lemma}

\begin{proof}
By Lemma \ref{lem:SL2-semilinear-part-trivial}, every element of \(\mathbb F_Q P\setminus\mathbb{F}_q P\) is a singleton orbit of \((G_{\rm geom})_P\). By Lemma~\ref{lem:suborbits-components}, each such singleton orbit provides an absolutely irreducible component of \(\mathcal C_f\) of bidegree \((1,1)\), that is a line.
By Lemma \ref{lem:linear-components}, 
such line has equation $X-\lambda Y=0$ with $\lambda\in\mathbb{F}_{q^{h(f,\ell)}}\setminus\mathbb{F}_q$.
Distinct singleton suborbits give distinct components; since $|\mathbb F_QP\setminus\mathbb F_q P|=q^r-q$, the curve \(\mathcal C_f\) has at least \(q^r-q\) linear components.
On the other hand, by Lemma~\ref{lem:linear-components}, the number of linear components of $\mathcal{C}_f$ 
is exactly \(q^{h(f,\ell)}-q\).
Therefore \( q^{h(f,\ell)}-q\ge q^r-q\), and hence \(h(f,\ell)\ge r\).
\end{proof}

We finally conclude the treatment of the \({\rm SL}(2,Q)\)-alternative.

\begin{proposition}\label{prop:SL2-LP}
Assume that $(q,d)\notin\{(2,2),(2,4)\}$ and
\[
{\rm SL}(2,q^{d/2})\trianglelefteq G_{\rm geom}
\trianglelefteq G_{\rm arith}\leq \Gamma L_q(2,q^{d/2}).
\]
\begin{itemize}
\item If $0<\ell<d$, then 
$\ell=d/2$ and $f$ is a binomial with $J=\{0,d\}$.
\item If $f$ is exceptional scattered, then $\ell=d/2$ and $f$ is a binomial of LP type.
\end{itemize}
\end{proposition}

\begin{proof}
We first prove the first item, so let $0<\ell<d$.
Put $r=d/2$, and suppose first that $0<\ell\leq r$.
Since $(q,d)\notin\{(2,2),(2,4)\}$, that is $(q,r)\neq(2,1),(2,2)$, we can apply Lemma~\ref{lem:SL2-forces-large-h} and obtain \(h(f,\ell)\ge r\). 
Since \(f\) is \(\ell\)-normalized and \(0<\ell<d\), we have $0\in J$ and $d\in J$.
Hence \(h(f,\ell)\) divides both \(\ell\) and \(d-\ell\). Therefore $h(f,\ell)\mid d=2r$.
Since \(0<\ell<d\), the equality \(h(f,\ell)=2r\) is impossible. Together with \(h(f,\ell)\ge r\), this implies $h(f,\ell)=r$. 
In particular, $r$ divides $\ell$. As \(0<\ell\le r\), we obtain \( \ell=r=d/2\).
Now let \(j\in J\). Since $r=h(f,\ell)$ divides $\ell-j=r-j$, we get that $r$ divides $j$; as $0\leq j\leq 2r$, this yields $j\in\{0,r,2r\}$. Being $f$ $\ell$-normalized with $\ell=r>0$, we obtain \( J\subseteq\{0,2r\}=\{0,d\}\). 
Since $d>\ell>0$ and $f$ is $\ell$-normalized, both exponents occur, i.e. $J=\{0,d\}$ and \(f(X)=\displaystyle{\delta X+ X^{q^d}}\) for some $\delta\in\mathbb{F}_{q^n}\setminus\{0\}$.

Suppose now that  \( r<\ell<d\), and apply the adjoint shift of Section \ref{sec:shift}.
In analogy with the proof of Lemma \ref{lem:adjoint-shift}, note that $f^\star(x)-t^{q^{d-\ell}}x^{q^{d-\ell}}\in\mathbb{F}_{q^n}(t)[x]$ ($t$ a transcendental over $\mathbb{F}_{q^n}$) has the same roots as the adjoint $\widehat{L_t}(x)$ of $L_t(x)=f(x)-tx^{q^\ell}$ with respect to the trace inner product. Therefore, the root space $V^\star$ of $f^\star(x)-t^{q^{d-\ell}}x^{q^{d-\ell}}$ is the orthogonal complement of the image of $L_t$ with respect to the trace inner product, and hence it is canonically isomorphic, as a module over the monodromy groups, to the dual of $V$. Moreover, the geometric and arithmetic Galois groups of $f^\star(x)-t^{q^{d-\ell}}x^{q^{d-\ell}}$ are isomorphic to $G_{\rm geom}$ and $G_{\rm arith}$, and act on $V^\star$ with the dual actions of the actions of  $G_{\rm geom}$ and $G_{\rm arith}$ on $V$. Since in dimension two the dual of the natural action of ${\rm SL}(2,Q)$ is equivalent to the natural action, the polynomial $f^\star$ of index $d-\ell$ falls in
the same two-dimensional special linear alternative as $f$.
Hence, as $0<d-\ell\leq r$, the case discussed above applies to $f^\star$, which is $(d-\ell)$-normalized up to a nonzero scalar by Remark \ref{rem:scal}: this yields $d-\ell=r$ and $J^\star=\{0,d\}$, where $J^\star$ is the support of $f^\star$. In particular $\ell=d-r=r$, which contradicts $r<\ell$; hence the case $r<\ell<d$ does not occur, and the first item is proved.

We now prove the second item, so let $f$ be exceptional scattered.
We first show that $\ell\notin\{0,d\}$. Assume by contradiction that $\ell\in\{0,d\}$. Then $f$ is a monomial of pseudoregulus type: this follows from \cite{MR3812212,MR4190573} if $\ell=0$, and from \cite{MR3812212,MR4190573} applied to $f^\star$ if $\ell=d$, by Remark \ref{rem:scal} and Lemma \ref{lem:adjoint-shift}. Thus $f(x)=x^{q^d}$ with $\ell=0$, or $f(x)=x$ with $\ell=d$, and in both cases
\[
N_f(X,Y)=\pm\left(XY^{q^d}-X^{q^d}Y\right)=\pm XY\prod_{\lambda^{q^d-1}=1}(X-\lambda Y)
\]
splits into linear factors over $\overline{\mathbb{F}}_{q^n}$. By Lemma \ref{lem:suborbits-components}, all the suborbits of $(G_{\rm geom})_P$ are singletons, so that $(G_{\rm geom})_P=\{1\}$ and $|G_{\rm geom}|=q^d-1$. Since $\left|{\rm SL}(2,q^{d/2})\right|=q^{d/2}(q^d-1)>q^d-1$, the assumption ${\rm SL}(2,q^{d/2})\trianglelefteq G_{\rm geom}$ cannot hold, a contradiction.

Therefore $0<\ell<d$ and, by the first item, $\ell=d/2$ and $f(X)=\delta X+X^{q^d}$ with $\delta\in\mathbb{F}_{q^n}\setminus\{0\}$.
It is known that such a binomial is scattered of index $d/2$ over an extension $\mathbb{F}_{q^N}$ of $\mathbb{F}_{q^n}$ precisely under the usual LP conditions
\begin{equation}\label{eq:condLP}
\gcd(d/2,N)=1,
\qquad
\Norm_{q^N/q}(\delta)\neq1.
\end{equation}
If the conditions \eqref{eq:condLP} fail for $N=n$, then they fail for every multiple $N$ of $n$; if the conditions \eqref{eq:condLP} are satisfied for $N=n$, then there exist infinitely many multiples $N=nm$ of $n$ such that $\gcd(d/2,N)=1$ and $\Norm_{q^{N}/q}(\delta)=\left(\Norm_{q^{n}/q}(\delta)\right)^m\ne1$.
Therefore, the exceptionality of $f$ coincides with the two conditions $\gcd(d/2,n)=1$ and $\Norm_{q^{n}/q}(\delta)\ne1$, that is, with $f$ being a binomial of LP type.
\end{proof}

\section{The sporadic cases}\label{sec:sporadic}

In this section, with the same notation as in the previous sections on the $\ell$-normalized polynomial $f$ and the scatteredness curve $\mathcal{C}_f$, we deal with the sporadic cases in
Theorem~\ref{th:hering_here}, in which
\begin{equation}\label{eq:spor}
    (q,d)\in\{(5,2),(7,2),(11,2),(19,2),(23,2),(29,2),(59,2),(2,4),(3,4),(3,6)\}.
\end{equation}

We shall use the known classification of exceptional scattered monic
polynomials of indices \(0\) and \(1\) in \cite{MR3812212}, and the partial classification results for index \(2\) in \cite{MR4190573}. We shall also use the classification for prime values of \(d\) \cite[Theorem~1.1]{MR4163074}, as well as the classification for $d$ odd and the partial results for $d$ even in \cite[Theorems~1.1 and~1.2]{bartoli2022towards}.

\begin{lemma}\label{lem:small-indices}
Suppose that \(f\) is exceptional scattered and $(q,d)$ satisfies the condition \eqref{eq:spor}.
If $(q,d,\ell)\ne(2,4,2)$ and $(q,d,\ell)\ne(3,6,3)$, then $f$ belongs to one of the  two known families, i.e. $f$ is either a monomial of pseudoregulus type or a binomial of LP type.
\end{lemma}

\begin{proof}
By the assumption, $\min\{\ell,d-\ell\}\leq2$; moreover, $q$ is odd unless $(q,d)=(2,4)$, in which case $\min\{\ell,d-\ell\}\leq1$ because $(q,d,\ell)\ne(2,4,2)$.

If $\ell=0$, the claim is proved in \cite{MR3812212} and \cite[Section 5]{MR4190573}; if $\ell=1$, the claim is proved in \cite{MR3812212}; if $\ell=2$, the claim is proved in \cite[Corollary 1.5]{MR4190573}, as $q$ is odd.
If $d-\ell$ is $0$, $1$, or $2$, then we argue in the same way for $f^\star$, which is $(d-\ell)$-normalized after a suitable scalar multiplication (see Remark \ref{rem:scal}), and is exceptional scattered (see Lemma \ref{lem:adjoint-shift}). We obtain that (a scalar multiple of) $f^\star$ belongs to one of the two known families. 
If $f^\star$ is a monomial of pseudoregulus type of index $d-\ell$, then $f$ is a monomial of pseudoregulus type of index $\ell$; if (a scalar multiple of) $f^\star$ is a binomial of LP type of index $d-\ell$, then $f$ is a binomial of LP type of index $\ell$.
\end{proof}

The cases in \eqref{eq:spor} that are not covered by Lemma \ref{lem:small-indices} are considered in the next two lemmas.

\begin{lemma}\label{lem:q2-d4-intermediate}
Let $(q,d,\ell)=(2,4,2)$. Then $f$ is not exceptional scattered.
\end{lemma}

\begin{proof}
As $f$ is $2$-normalized and $d=4$, we know that $\{0,4\}\subseteq J$ and $2\notin J$.

Suppose that $J=\{0,4\}$, i.e. $f(X)$ is a binomial $\delta X+X^{2^4}$ for some $\delta\in\mathbb{F}_{2^n}\setminus\{0\}$. Then $\Norm_{2^n/2}(\delta)\in\mathbb{F}_{2}$ is not zero, and hence is $1$. Therefore $f$ is not scattered over $\mathbb{F}_{2^n}$, see \cite{MR1749427}; in particular, $f$ is not exceptional scattered.

Suppose that $J\ne\{0,4\}$, so that $1\in J$ or $3\in J$. As suggested in \cite[Remark 4.2]{MR4190573}, we can go through the proof of \cite[Proposition 4.1]{MR4190573} and obtain an improved estimate when $(q,d,\ell)=(2,4,2)$, $\{0,4\}\subset J$, and $1$ or $3$ is in $J$. We do it explicitly. With the notation of \cite[Proposition 4.1]{MR4190573} and its proof, we have that $k_M=4$; when $k_M=4$, the arguments in the proof of \cite[Proposition 4.1]{MR4190573} hold not only for $q$ odd but also for $q$ even. Also, $t=2$, and $k_1$ is $1$ or $3$, so that $\gcd(t,k_1,\ldots,k_M)=1$ and $I$ is a set of size $|I|=2^1+1=3$. Hence in \cite[Equation (4.2)]{MR4190573} we can replace $(q^t+1)$ with $(q^1+1)=3$, and obtain an upper bound which is not compatible with the lower bound in \cite[Equation (4.1)]{MR4190573}. This implies that the claim of \cite[Proposition 4.1]{MR4190573} holds: the scatteredness curve $\mathcal{C}_f$ contains an absolutely irreducible component which is defined over $\mathbb{F}_{q^n}$.
By Lemma \ref{lem:hasse-weil-obstruction}, $f$ is not exceptional scattered.
\end{proof}

\begin{lemma}\label{lem:lastspor}
    Let $(q,d,\ell)=(3,6,3)$ and $f$ be exceptional scattered. Then $f$ is a binomial of LP type.
\end{lemma}

\begin{proof}
Since $f$ is $\ell$-normalized, we have $0\in J$, $6\in J$ and $3\notin J$. If $J=\{0,6\}$, then $f$ is a binomial $\delta X+X^{3^6}$ with $\delta\in\mathbb{F}_{3^n}\setminus\{0\}$, and the scatteredness of $f$ over $\mathbb{F}_{3^n}$ yields that the LP conditions \eqref{eq:condLP} hold, i.e. $f$ is a binomial of LP type.

Now suppose that $f$ is not a binomial of LP type, so that $J$ contains some $j_0\in\{1,2,4,5\}$. 
By Proposition \ref{prop:SL2-LP}, the ${\rm SL}(2,3^{6/2})$ alternative does not hold, that is, $f$ does not satisfy 
\[{\rm SL}(2,27)\trianglelefteq G_{\rm geom}\trianglelefteq G_{\rm arith}\leq \Gamma L_3(2,27).\]
Also, the one-dimensional semilinear alternative does not hold, since $f$ is not a monomial and hence Proposition \ref{prop:one-dimensional-case} does not apply.
By Propositions \ref{prop:SL-e-geq-3}, \ref{prop:symplectic} and \ref{prop:G2}, $f$ satisfies one of the sporadic cases, namely the case E4. in \cite[Section 5, pp. 443-444]{Hering1974}; in this case, $G_{\rm geom}$ and $G_{\rm arith}$ contain a normal subgroup $G$ isomorphic to ${\rm SL}(2,13)$. This is described in \cite{Hering1970}, where Hering constructs a non-desarguesian plane of order $27$ admitting a 2-transitive collineation group $H=V\rtimes G$; the transitive action of $G$ in Hering's classification \cite{Hering1974,Hering1985} is exactly the action of $G$ on $V\cong\mathbb{F}_3^6$, which is transitive on $V\setminus\{0\}$.

By MAGMA computation \cite{magma}, there are exactly four $2$-transitive groups of degree $729$ whose one-point stabilizer has a normal subgroup isomorphic to ${\rm SL}(2,13)$; namely, in Magma, the groups ${\rm PrimitiveGroup}(729,i)$ with $i\in\{239,240,277,366\}$.
For every $i\in\{239,240,366\}$, the one-point stabilizer of ${\rm PrimitiveGroup}(729,i)$ is isomorphic to ${\rm SL}(2,13)$, and the stabilizer of a nonzero vector in it has orbits of lengths $1^9$, $3^{240}$ on $V$; while the one-point stabilizer of ${\rm PrimitiveGroup}(729,277)$ contains a subgroup isomorphic to ${\rm SL}(2,13)$ with index $2$.

In \cite[Corollary 2.8]{MR4163074}, the following property was proved for the exceptional scattered polynomial $f$: up to replacing $\mathbb{F}_{q^n}$ with a sufficiently large finite extension over which $f$ is scattered, we have $G_{\rm geom}\ne G_{\rm arith}$. Therefore, $G_{\rm arith}$ is the one-point stabilizer of ${\rm PrimitiveGroup}(729,277)$ while $G_{\rm geom}$ is the one-point stabilizer of ${\rm PrimitiveGroup}(729,i)$ for some $i\in\{239,240,366\}$. In particular, for any point $P$ in the geometric fibre of $\phi$, $(G_{\rm geom})_{P}$ has $8$ singleton orbits on the fibre, plus one singleton orbit given by the zero vector.

Thus, by Lemma \ref{lem:suborbits-components}, the $8$ singleton orbits of $(G_{\rm geom})_P$ on $V\setminus\{0\}$ correspond to $8$ lines over $\overline{\mathbb{F}}_{3^n}$, namely the $q-1=2$ lines $X-\lambda Y=0$ with $\lambda\in\mathbb{F}_3^\ast$, together with $6$ linear components of $\mathcal{C}_f$. By Lemma \ref{lem:linear-components}, the number of linear components of $\mathcal{C}_f$ is $3^{h(f,3)}-3$, whence
\[h(f,3)=\gcd\{|3-j|\colon j\in J\}=2.\]
On the other side, from $\{0,j_0,6\}\subseteq J$ we get $h(f,3)=\gcd\left(3,|3-j_0|\right)=1$, as $|3-j_0|\in\{1,2\}$. This contradiction proves the claim.
\end{proof}

The previous three lemmas prove the following result.

\begin{corollary}\label{cor:spor}
The sporadic cases \eqref{eq:spor} yield no new exceptional scattered polynomials other than the monomials of pseudoregulus type and the binomials of LP type.    
\end{corollary}

We are finally in the position to prove the main classification, Theorem \ref{th:main-reduction}.

\begin{proof}[Proof of Theorem \ref{th:main-reduction}]
Let $f$ be an $\ell$-normalized exceptional scattered polynomial of index $\ell$.
The possibilities for the monodromy groups $G_{\rm geom}$ and $G_{\rm arith}$ of $f$ are listed in Theorem \ref{th:hering_here}.
The one-dimensional semilinear alternative implies that $f$ is a monomial of pseudoregulus type, see Proposition \ref{prop:one-dimensional-case}. The $e$-dimensional special linear alternative with $e\geq3$, the symplectic alternative, and the $G_2$-alternative, are excluded in Propositions \ref{prop:SL-e-geq-3}, \ref{prop:symplectic}, and \ref{prop:G2}; recall Remark \ref{rem:spprime} for the symplectic alternative.
The two-dimensional special linear alternative implies that $f$ is a binomial of LP type, see Proposition \ref{prop:SL2-LP}; the two pairs excluded there are dealt with separately. If $(q,d)=(2,4)$, then $(q,d)$ is one of the sporadic pairs \eqref{eq:spor} and the claim follows from Corollary \ref{cor:spor}. If $(q,d)=(2,2)$, then $\ell\leq d=2$ and $\min\{\ell,d-\ell\}\leq1$, so that the claim follows from \cite{MR3812212} if $\ell\in\{0,1\}$, and from \cite{MR3812212} applied to $f^\star$ if $\ell\in\{1,2\}$, by Remark \ref{rem:scal} and Lemma \ref{lem:adjoint-shift}.
The sporadic alternatives yield no other exceptional polynomials, see Corollary \ref{cor:spor}.
Therefore, Theorem \ref{th:main-reduction} is proved.
\end{proof}

\section{Monodromy of exceptional scattered polynomials}\label{sec:monodromy}

For a thorough description of exceptional scattered polynomials, we describe in the following propositions their monodromy.

\begin{proposition}\label{prop:monodromy-monomial}
    Let $f(x)=x^{q^d}\in\mathbb{F}_{q^n}[x]$ be exceptional scattered of index $0$, with $\gcd(d,n)=1$. Then
    \[
    G_{\rm geom}\cong {\rm GL}(1,q^d),\qquad G_{\rm arith}\cong \Gamma L_q(1,q^d).
    \]
\end{proposition}

\begin{proof}
Given a root $z$ of the irreducible polynomial
\[F(x):=(x^{q^d}-tx)/x=x^{q^d-1}-t\in\mathbb{F}_{q^n}(t)[x],\]
where $t$ is a transcendental over $\mathbb{F}_{q^n}$, the set of all roots of $F(x)$ is $\{\lambda z\,\colon\,\lambda\in\mathbb{F}_{q^d}^*\}$. It follows that $G_{\rm geom}$ contains the cyclic and transitive group of order $q^d-1$ generated by $\psi:z\mapsto\varepsilon z$, where $\varepsilon$ is a primitive element of $\mathbb{F}_{q^d}$, so that ${\rm GL}(1,q^d)\cong\langle\psi\rangle\leq G_{\rm geom}$. Since
\[
N_f(X,Y)=XY^{q^d}-YX^{q^d}=-XY\prod_{\lambda^{q^d-1}=1}(X-\lambda Y)
\]
splits into linear factors over $\overline{\mathbb{F}}_{q^n}$, Lemma \ref{lem:suborbits-components} shows that the one-point stabilizer in $G_{\rm geom}$ is the identity, so that $G_{\rm geom}$ is sharply transitive. Therefore $G_{\rm geom}\cong {\rm GL}(1,q^d)$.

Since $\varepsilon$ is a primitive element of $\mathbb{F}_{q^d}$ and $\gcd(d,n)=1$, the orbit
\[\left\{X-\varepsilon^{q^{ni}} Y\;\colon\; i=0,\ldots,d-1\right\}\]
of the linear factor $X-\varepsilon Y$ under the $\mathbb{F}_{q^n}$-Frobenius map has size $d$; thus, their product
\[
\prod_{i=0}^{d-1}\left(X-\varepsilon^{q^{ni}}Y\right)
\]
is a component of $N_f(X,Y)$ which is defined over $\mathbb{F}_{q^n}$, irreducible over $\mathbb{F}_{q^n}$, of bidegree $(d,d)$.
By Lemma \ref{lem:suborbits-components}, this component gives an arithmetic suborbit $\Omega$ of $(G_{\rm arith})_P$ of length $d$, where $P$ is a point of the geometric generic fibre.
Therefore $\left|(G_{\rm arith})_P\right|\geq d$, while $(G_{\rm geom})_P=\{1\}$, and hence
\[
|G_{\rm arith}|=\left|G_{\rm geom}\right|\cdot\left|(G_{\rm arith})_P\right|\geq (q^d-1)\,d=\left|\Gamma L_q(1,q^d)\right|,
\]
since $d=\left|{\rm Gal}(\mathbb{F}_{q^d}/\mathbb{F}_q)\right|$. As $G_{\rm arith}\leq \Gamma L_q(1,q^d)$, this implies that $G_{\rm arith}\cong \Gamma L_q(1,q^d)$. 
\end{proof}

\begin{proposition}\label{prop:monodromy-LP}
Let $f(x)=\delta x+x^{q^d}\in\mathbb{F}_{q^n}[x]$ be exceptional scattered of index $d/2$, with $\Norm_{q^n/q}(\delta)\notin \{0,1\}$,  $\gcd(d/2,n)=1$, and $
s=\operatorname{ord}_{\mathbb F_q^*}\left(\Norm_{q^{n}/q}(\delta)\right)$. Then
\[
G_{\rm geom}\cong {\rm SL}(2,q^{d/2}),\qquad G_{\rm arith}\cong{\rm SL}(2,q^{d/2})\rtimes C_{sd/2}.
\]
\end{proposition}

\begin{proof}
Note that $q>2$: indeed, $\mathbb{F}_2^*=\{1\}$ and $\Norm_{q^n/q}(\delta)\notin\{0,1\}$ imply $q\neq2$. In particular $(q,d/2)\neq(2,1),(2,2)$, and Lemma \ref{lem:SL2-semilinear-part-trivial} applies below.

The factorization over $\overline{\mathbb{F}}_{q^n}$ of the numerator in \eqref{eq:curve} is as follows: 
 \[N_f(X,Y)=X^{q^{d/2}}(\delta Y+Y^{q^d})-Y^{q^{d/2}}(\delta X+X^{q^d})\]
 \[
 =(X^{q^{d/2}}Y-Y^{q^{d/2}}X)\left(\delta-(X^{q^{d/2}}Y-Y^{q^{d/2}}X)^{q^{d/2}-1}\right)
 \]
\begin{equation}\label{eq:LPgeom}
=-XY\cdot\prod_{\lambda^{q^{d/2}-1}=1}(X-\lambda Y)\cdot\prod_{\mu^{q^{d/2}-1}=\delta}\left( X^{q^{d/2}}Y-Y^{q^{d/2}}X-\mu \right).\end{equation}
The factors $X^{q^{d/2}}Y-Y^{q^{d/2}}X-\mu$ with $\mu^{q^{d/2}-1}=\delta$ are absolutely irreducible since they define nonsingular projective plane curves. Then the factors in \eqref{eq:LPgeom} (minus the factors $X$ and $Y$) describe the suborbits of $G_{\rm geom}$ according to Lemma \ref{lem:suborbits-components}. There are $q^{d/2}-1$ factors of bidegree $(1,1)$ and $q^{d/2}-1$ factors of bidegree $(q^{d/2},q^{d/2})$. For $P\in V\setminus\{0\}$, this corresponds to the orbits of ${\rm SL}(2,q^{d/2})_{P}\cong \mathbb{F}_{q^{d/2}}$ on $V\setminus\{0\}$, namely $q^{d/2}-1$ singleton orbits $\{\lambda P\}$ with $\lambda\in\mathbb{F}_{q^{d/2}}^*$, and $q^{d/2}-1$ orbits of length $q^{d/2}$. By Lemma \ref{lem:SL2-semilinear-part-trivial} we have $(G_{\rm geom})_P\leq {\rm GL}(2,q^{d/2})$. Since ${\rm GL}(2,q^{d/2})_P$ is sharply transitive on $V\setminus\langle P\rangle$, where $\langle P\rangle$ is the $\mathbb{F}_{q^{d/2}}$-subspace spanned by $P$, no subgroup of ${\rm GL}(2,q^{d/2})$ strictly containing ${\rm SL}(2,q^{d/2})$ can have the same subdegrees of ${\rm SL}(2,q^{d/2})$. Therefore, $G_{\rm geom}\cong{\rm SL}(2,q^{d/2})$.

It remains to determine $G_{\rm arith}$. Let $E$ be the splitting field of $f(x)-tx^{q^{d/2}}\in\mathbb F_{q^n}(t)[x]$, $V\subseteq E$ be the $\mathbb{F}_q$-space of its roots, and
$k=E\cap\overline{\mathbb F}_q$ be the full constant field of $E$. Then
$G_{\rm geom}={\rm Gal}(E/k(t))$, $G_{\rm arith}={\rm Gal}(E/\mathbb F_{q^n}(t))$, and the restriction of $G_{\rm arith}$ to $k$ induces an isomorphism $G_{\rm arith}/G_{\rm geom}\cong{\rm Gal}(k/\mathbb F_{q^n})$,
the latter group being cyclic and generated by 
$\lambda\mapsto \lambda^{q^n}$.
Recall in particular that the degree of the finite extension $k/\mathbb{F}_{q^n}$ equals the index of $G_{\rm geom}$ in $G_{\rm arith}$.

\begin{comment}
\medskip\emph{Step 1.} 
$V$ is a $2$-dimensional $\mathbb F_{q^{d/2}}$-space; fix a basis $u,v$ and put
\[
w=uv^{q^{d/2}}-u^{q^{d/2}}v\neq0 .
\]
From $P^{q^{d}}=tP^{q^{d/2}}-\delta P$ for $P\in V$,
\[
w^{q^{d/2}}=u^{q^{d/2}}\bigl(tv^{q^{d/2}}-\delta v\bigr)-\bigl(tu^{q^{d/2}}-\delta u\bigr)v^{q^{d/2}}=\delta w,
\qquad\text{i.e.}\qquad w^{q^{d/2}-1}=\delta .
\]
Hence $w$ is algebraic over $\mathbb F_q$, so $w\in k$; moreover $\mathbb F_{q^{d/2}}\subseteq E$
(ratios of elements of $V$), so $\mathbb F_{q^{d/2}}\subseteq k$.
\end{comment}

The root space $V$ is a $2$-dimensional $\mathbb{F}_{q^{d/2}}$-space; since ratios of elements of $V\subseteq E$ are in $E$, this implies $\mathbb{F}_{q^{d/2}}\subseteq E$, and hence $\mathbb{F}_{q^{d/2}}\subseteq k$.
Fix an $\mathbb{F}_{q^{d/2}}$-basis $\{u,v\}$ of $V$, and define
\[w=uv^{q^{d/2}}-u^{q^{d/2}}v.\]
As $u,v$ are $\mathbb{F}_{q^{d/2}}$-independent, $w$ is nonzero. Since $u,v$ are roots of $f(x)-tx^{q^{d/2}}$, we have
\[
w^{q^{d/2}}=u^{q^{d/2}}\bigl(tv^{q^{d/2}}-\delta v\bigr)-\bigl(tu^{q^{d/2}}-\delta u\bigr)v^{q^{d/2}}=\delta w,
\qquad\text{whence}\qquad w^{q^{d/2}-1}=\delta.
\]
Define the form 
$(u_1,u_2)\mapsto\langle u_1,u_2\rangle=u_1 u_2^{q^{d/2}}-u_1^{q^{d/2}}u_2$ on $V$; such form is $\mathbb{F}_{q^{d/2}}$-bilinear and alternating, and hence it satisfies 
\[\langle u_1,u_2\rangle=\langle u,v\rangle\cdot\det_{\left\{u,v\right\}}(u_1,u_2)=w\cdot\det_{\left\{u,v\right\}}(u_1,u_2),\]
where $\det_{\left\{u,v\right\}}(u_1,u_2)$ is the determinant of the matrix whose columns are the coordinates of $u_1$ and $u_2$ in the basis $\{u,v\}$. 

Let $\sigma\in G_{\rm arith}$ and $\theta_\sigma=\sigma|_{\mathbb{F}_{q^{d/2}}}$, so that $\sigma$ is $\theta_\sigma$-semilinear on $V$; let $A_{\sigma}\in{\rm GL}(2,q^{d/2})$ be the matrix associated to the linear part of $\sigma$ in the basis $\{u,v\}$. 
Then $\langle\sigma(u),\sigma(v)\rangle=w\cdot\det(A_{\sigma})$.
Also, since $\sigma$ is a field automorphism, we have $\langle\sigma(u),\sigma(v)\rangle=\sigma(\langle u,v\rangle)=\sigma(w)$.
Therefore, 
\begin{equation}\label{eq:det}
\sigma(w)=\det(A_\sigma)\,w .
\end{equation}

Fron now on, assume that $\sigma|_k$ acts as $\lambda\mapsto\lambda^{q^n}$, so that $\sigma$ induces a generator of $G_{\rm arith}/G_{\rm geom}$.
For any $j\geq1$, $w\in k$ implies that $\sigma^j(w)=w^{q^{nj}}$, while Equation \eqref{eq:det} implies that $\sigma^j(w)=\det(A_{\sigma^j})w$; thus, $w^{q^{nj}-1}=\det(A_{\sigma^j})$.
Since $G_{\rm geom}\cong{\rm SL}(2,q^{d/2})$, we have that $\sigma^j\in G_{\rm geom}$ if and only if $\theta_{\sigma}^j={\rm id}$ and $\det(A_{\sigma^j})=1$. As $\gcd(d/2,n)=1$, the first condition $\theta_{\sigma}^j={\rm id}$ reads $\frac{d}{2}\mid j$; the second condition $\det(A_{\sigma^j})=1$ reads $w^{q^{nj}-1}=1$.
Now, from $\gcd(d/2,n)=1$ we get
\[
w^{q^{nd/2}-1}=(w^{q^{d/2}-1})^{1+q^{d/2}+\cdots+q^{(n-1)d/2}}=\Norm_{q^n/q}(\delta);
\]
as $\Norm_{q^n/q}(\delta)\in\mathbb{F}_q$, we have for any $i\geq1$ that
\[w^{q^{nid/2}-1}=(\Norm_{q^n/q}(\delta))^{1+q^{nd/2}+\cdots+q^{n(i-1)d/2}}=(\Norm_{q^n/q}(\delta))^i,\]
so that $w^{q^{nid/2}-1}=1$ exactly when $s$ divides $i$. Therefore $\sigma^j\in G_{\rm geom}$ if and only if $sd/2\mid j$, i.e.
\[
G_{\rm arith}/G_{\rm geom}\cong C_{sd/2}.
\]

\begin{comment}
\medskip
\emph{Step 3: the index is $ds/2$.} Pick $\sigma\in G_{\rm arith}$ with $\sigma|_k=\varrho|_k$; then
$\bar\sigma$ generates $G_{\rm arith}/G_{\rm geom}$. By Step 2, $\sigma^{j}\in G_{\rm geom}$ if and only
if $\theta_\sigma^{\,j}={\rm id}$ and $\det(A_{\sigma^j})=1$. As $\gcd(d/2,n)=1$, $\theta_\sigma\colon x\mapsto x^{q^n}$
generates ${\rm Gal}(\mathbb F_{q^{d/2}}/\mathbb F_q)$, so the first condition reads $\frac{d}{2}\mid j$; by \eqref{eq:det}
and $w\in k$ the second reads $w^{q^{nj}-1}=1$. Now
\[
w^{q^{nd/2}-1}=\bigl(w^{q^{d/2}-1}\bigr)^{1+q^{d/2}+\cdots+q^{(n-1)d/2}}
=\delta^{1+q^{d/2}+\cdots+q^{(n-1)d/2}}=\Norm_{q^{n}/q}(\delta)=:c,
\]
again because $\gcd(d/2,n)=1$; hence, for $j=di/2$, $w^{q^{nid/2}-1}=c^{\,i}$ (as $c\in\mathbb F_q$), which equals
$1$ exactly when $s\mid i$. Thus $\sigma^{j}\in G_{\rm geom}$ if and only if $\frac{ds}{2}\mid j$, i.e.
\[
G_{\rm arith}/G_{\rm geom}\cong C_{ds/2}.
\]
\end{comment}

Finally, we show that the extension $G_{\rm arith}/G_{\rm geom}$ splits. To this aim, recall that the extension ${\rm \Gamma L}_q(2,q^{d/2})/{\rm SL}(2,q^{d/2})$ splits: for instance, define $\Delta\leq {\rm \Gamma L}_q(2,q^{d/2})$ as the set of maps $\lambda u+\mu v\mapsto \lambda^{q^i}au+\mu^{q^i}v$ for $a\in\mathbb{F}_{q^{d/2}}^*$ and $0\leq i<d/2$; then $\Delta\leq {\rm \Gamma L}_q(2,q^{d/2})$ satisfies $\Delta\cap{\rm SL}(2,q^{d/2})=\{1\}$ and $|\Delta|\cdot|{\rm SL}(2,q^{d/2})|=|{\rm \Gamma L}_q(2,q^{d/2})|$, so that ${\rm \Gamma L}_q(2,q^{d/2})={\rm SL}(2,q^{d/2})\rtimes \Delta$.
Since
${\rm SL}(2,q^{d/2})=G_{\rm geom}\le G_{\rm arith}\le{\rm SL}(2,q^{d/2})\Delta$, the modular law gives
\[
G_{\rm arith}={\rm SL}(2,q^{d/2})\rtimes\bigl(G_{\rm arith}\cap\Delta\bigr).
\]
As it was previously shown that $G_{\rm arith}\cap\Delta\cong G_{\rm arith}/G_{\rm geom}\cong C_{ds/2}$, this provides the claim
\[
G_{\rm arith}\cong{\rm SL}(2,q^{d/2})\rtimes C_{ds/2}.
\]
\end{proof}

\section*{Acknowledgements}

The authors thank the Italian National Group for Algebraic and Geometric
Structures and their Applications (GNSAGA--INdAM) which supported the
research. The third author was also funded by the project FAR-FIM-2025 of the University of Modena and Reggio Emilia and by the INdAM-GNSAGA Project E53C25002010001.

\section*{Declarations}

{\bf Conflicts of interest.} The authors have no conflicts of interest to
declare that are relevant to the content of this article.

\bibliographystyle{plain}
\bibliography{BIB}

\end{document}